\documentclass[a4paper,12pt]{amsart}

\usepackage[top=3cm,left=2.5cm,right=2.5cm,bottom=3cm]{geometry}
\usepackage{relsize}
\usepackage{lineno}
\usepackage{hyperref}
\usepackage{amsmath,amsthm,pb-diagram,amssymb,comment}
\usepackage{amsfonts,graphicx,color}
\usepackage{enumitem, fancyhdr, dsfont}
\usepackage{thmtools,cleveref}
\usepackage[normalem]{ulem}
\usepackage{stmaryrd}
\usepackage{textcomp}
\usepackage{mathtools}
\usepackage{contour}
\usepackage{fontawesome5}
\usepackage{tikz,float}
\usepackage{chemformula}
\usepackage{xcolor} 
\newlist{steps}{enumerate}{1}
\setlist[steps, 1]{label = Step \arabic*:}
\usepackage{multicol,lineno}

\allowdisplaybreaks 

\hypersetup{
    colorlinks=true,
    linkcolor=dodger,
    filecolor=dodger,
    urlcolor=dodger,
    citecolor=dodger,
}

\setlist{topsep=0ex,itemsep=1ex}

    \newcommand{\thzfc}{\mathrm{ZFC}}

    \newcommand{\Awf}{\mathcal{A}}

    \newcommand{\Ewf}{\mathcal{E}}

    \newcommand{\Iwf}{\mathcal{I}}
    \newcommand{\Jwf}{\mathcal{J}}
    
    \newcommand{\Mwf}{\mathcal{M}}
    \newcommand{\Nwf}{\mathcal{N}}
    
    \newcommand{\Pwf}{\mathcal{P}}
    \newcommand{\Swf}{\mathcal{S}}

    \newcommand{\Zwf}{\mathcal{Z}}

    \newcommand{\bfrak}{\mathfrak{b}}
    \newcommand{\cfrak}{\mathfrak{c}}
    \newcommand{\dfrak}{\mathfrak{d}}

    \newcommand{\menos}{\smallsetminus}
    
    \newcommand{\pts}{\mathcal{P}}
    
    \newcommand{\frestr}{{\upharpoonright}}

    \DeclareMathOperator{\add}{add}
    \DeclareMathOperator{\cov}{cov}

    \DeclareMathOperator{\non}{non}
    \DeclareMathOperator{\cof}{cof}

    \newcommand{\Aor}{\mathbb{A}}
    
    \newcommand{\Cor}{\mathbb{C}}

    \newcommand{\Loc}{\mathbb{LOC}}

    \newcommand{\Por}{\mathbb{P}}

    \newcommand{\Ior}{\mathbb{I}}

    \newcommand{\Qnm}{\dot{\mathbb{Q}}}

    \newcommand{\SNwf}{\mathcal{SN}}

    \DeclareMathOperator{\cf}{cf}

    \newcommand{\la}{\langle}
    \newcommand{\ra}{\rangle}

\newcommand{\supLc}{\mathrm{supLc}}
\newcommand{\minLc}{\mathrm{minLc}}

\newcommand{\Rbf}{\mathbf{R}}
\newcommand{\Cv}{\mathrm{Cv}}

\newcommand{\Lc}{\mathrm{Lc}}

\newcommand{\aLc}{\mathbf{aLc}}

\newcommand{\Scal}{\mathcal{S}}

\newcommand{\blc}{\mathfrak{b}^{\mathrm{Lc}}}
\newcommand{\dlc}{\mathfrak{d}^{\mathrm{Lc}}}

\newcommand{\vfa}{\mathfrak{v}}

\newcommand{\leqT}{\leq_{\mathrm{T}}}
\newcommand{\eqT}{\cong_{\mathrm{T}}}

\DeclareMathOperator{\minadd}{minadd}
\DeclareMathOperator{\mincof}{mincof}
\DeclareMathOperator{\mincov}{mincov}
\DeclareMathOperator{\minnon}{minnon}
\DeclareMathOperator{\supcof}{supcof}
\DeclareMathOperator{\supcov}{supcov}
\DeclareMathOperator{\supadd}{supadd}
\DeclareMathOperator{\supnon}{supnon}

\newcommand{\set}[2]{\{#1 \colon #2\}}
\newcommand{\largeset}[2]{\left\{#1 \;:\; #2\right\}}
\newcommand{\seq}[2]{\la #1 \colon #2\ra}

\newcommand{\baire}{{}^{\omega}\omega}
\newcommand{\baireinc}{{}^{\uparrow\omega}\omega}
\newcommand{\cantor}{{}^{\omega}2}

\newcommand\subsetdot{\mathrel{\ooalign{$\subset$\cr
  \hidewidth\hbox{$\cdot\mkern3mu$}\cr}}}

\contourlength{0.8pt}
\newcommand{\lay}{\text{\ and\ }}

\newcommand{\NAwf}{\Nwf\!\Awf}
\newcommand{\MAwf}{\Mwf\Awf}
\newcommand{\IAwf}{\Iwf\Awf}
\newcommand{\EAwf}{\Ewf\Awf}

\newcommand{\Sbf}{\mathbf{S}}

\contourlength{0.8pt}

\newcount\skewfactor
\def\mathunderaccent#1#2 {\let\theaccent#1\skewfactor#2
\mathpalette\putaccentunder}
\def\putaccentunder#1#2{\oalign{$#1#2$\crcr\hidewidth
\vbox to.2ex{\hbox{$#1\skew\skewfactor\theaccent{}$}\vss}\hidewidth}}

	\definecolor{ultramarineblue}{rgb}{0.25, 0.4, 0.96}
\definecolor{cornellred}{rgb}{0.7, 0.11, 0.11}
\definecolor{cobalt}{rgb}{0.0, 0.28, 0.67}
\definecolor{bleudefrance}{rgb}{0.19, 0.55, 0.91}
\definecolor{darkblue}{rgb}{0.0, 0.0, 0.55}
\definecolor{ferrarired}{rgb}{1.0, 0.11, 0.0}
\definecolor{brandeisblue}{rgb}{0.0, 0.44, 1.0}
\definecolor{azure(colorwheel)}{rgb}{0.0, 0.5, 1.0}
\definecolor{aqua}{rgb}{0.0, 1.0, 1.0}
\definecolor{aguamarina}{cmyk}{0.85,0,0.33,0}
\definecolor{cafe}{cmyk}{0,0.81,1,0.60}
\definecolor{canela}{cmyk}{0.14,0.42,0.56,0}
\definecolor{darkgray}{cmyk}{0,0,0,0.50}
\definecolor{emerald}{cmyk}{0.91,0,0.88,0.12}
\definecolor{fresa}{cmyk}{0,1,0.50,0}
\definecolor{gold}{cmyk}{0,0.10,0.84,0}
\definecolor{lightgray}{cmyk}{0,0,0,0.30}
\definecolor{marron}{cmyk}{0,0.72,1,0.45}
\definecolor{melon}{cmyk}{0,0.29,0.84,0}
\definecolor{ladri}{cmyk}{0,0.77,0.87,0}
\definecolor{olive}{cmyk}{0.64,0,0.95,0.40}
\definecolor{orange}{cmyk}{0,0.42,1,0}
\definecolor{peach}{cmyk}{0,0.46,0.50,0}
\definecolor{pink}{cmyk}{0,0.10,0.10,0}
\definecolor{orange}{cmyk}{0,0.42,1,0}
\definecolor{pine}{cmyk}{0.92,0,0.59,0.25}
\definecolor{purple}{cmyk}{0.45,0.86,0,0}
\definecolor{violet}{cmyk}{0.07,0.90,0,0.34}
\definecolor{craneorange}{RGB}{252,187,6}
\definecolor{red(ncs)}{rgb}{0.77, 0.01, 0.2}
\definecolor{caribbeangreen}{rgb}{0.0, 0.8, 0.6}

\definecolor{aguamarina}{cmyk}{0.85,0,0.33,0}
\definecolor{cafe}{cmyk}{0,0.81,1,0.60}
\definecolor{canela}{cmyk}{0.14,0.42,0.56,0}
\definecolor{darkgray}{cmyk}{0,0,0,0.50}
\definecolor{emerald}{cmyk}{0.91,0,0.88,0.12}
\definecolor{fresa}{cmyk}{0,1,0.50,0}
\definecolor{gold}{cmyk}{0,0.10,0.84,0}
\definecolor{lightgray}{cmyk}{0,0,0,0.30}
\definecolor{marron}{cmyk}{0,0.72,1,0.45}
\definecolor{melon}{cmyk}{0,0.29,0.84,0}
\definecolor{ladri}{cmyk}{0,0.77,0.87,0}
\definecolor{olive}{cmyk}{0.64,0,0.95,0.40}
\definecolor{orange}{cmyk}{0,0.42,1,0}
\definecolor{peach}{cmyk}{0,0.46,0.50,0}
\definecolor{pink}{cmyk}{0,0.10,0.10,0}
\definecolor{orange}{cmyk}{0,0.42,1,0}
\definecolor{pine}{cmyk}{0.92,0,0.59,0.25}
\definecolor{purple}{cmyk}{0.45,0.86,0,0}
\definecolor{violet}{cmyk}{0.07,0.90,0,0.34}

\DeclareSymbolFont{extraup}{U}{zavm}{m}{n}
\DeclareMathSymbol{\varheart}{\mathalpha}{extraup}{86}
\DeclareMathSymbol{\vardiamond}{\mathalpha}{extraup}{87}

\definecolor{dodger}{rgb}{0.0,0.5,1.0}
\newcommand{\dodger}[1]{{\color{dodger}#1}}

\definecolor{amber}{rgb}{1.0,0.49,0.0}

\definecolor{ogreen}{RGB}{107,142,35}

\title[Directed schemes of ideals and cardinal characteristics, II]{
Directed schemes of ideals and cardinal characteristics, II:\\ the null additive ideal}

\author{Miguel A. Cardona}
\address{Faculty of Engineering, Instituci\'on Universitaria Pascual Bravo. Calle 73 No.~73A -- 226, Medell\'in, Colombia
}
\email{\href{mailto:miguel.cardona@pascualbravo.edu.co}{miguel.cardona@pascualbravo.edu.co}}
\urladdr{\url{https://sites.google.com/view/miacardonamo}}

\author{Diego A.~Mej\'ia}
\address{Graduate School of System Informatics, Kobe University. 1-1 Rokkodai-cho, Nada-ku, Kobe, Hyogo 657-8501 Japan}
\email{\href{mailto:damejiag@people.kobe-u.ac.jp}{damejiag@people.kobe-u.ac.jp}}
\urladdr{\url{https://researchmap.jp/mejia?lang=en}}

\author[I.E.~Rivera-Madrid]{Ismael E.\ Rivera-Madrid}
\address{Faculty of Engineering, Instituci\'on Universitaria Pascual Bravo. Calle 73 No. 73A - 226, Medell\'in, Colombia.}
\email{\href{mailto:ismael.rivera@pascualbravo.edu.co}{ismael.rivera@pascualbravo.edu.co}}

\subjclass[2020]{03E17; 03E05, 03E35}

\keywords{directed schemes of ideals, null-additive ideal, cardinal characteristics, forcing theory}

\thanks{This work is partially supported by Grants No.~PCT176 (first and second authors) and No.~PCT160 
(first and third authors), Dirección de Tecnología e Investigación, and the Oficina de Internacionalización of Institución Universitaria Pascual Bravo; and by the Grant-in-Aid for Scientific Research (C) 23K03198, Japan Society for the Promotion of Science (second author).}

\definecolor{sub0}{RGB}{29,32,137}
\definecolor{sub1}{RGB}{1,71,157}
\definecolor{sub2}{RGB}{1,104,183}
\definecolor{sub3}{RGB}{0,160,234}
\definecolor{sug}{RGB}{0,154,68}
\definecolor{suy}{RGB}{208,219,1}

\DeclareUnicodeCharacter{0301}{\'{e}}

\begin{document}

\makeatletter
\def\@roman#1{\romannumeral #1}
\newcommand{\startlist}{\ \@beginparpenalty=10000}
\makeatother

\newcounter{enuAlph}
\renewcommand{\theenuAlph}{\Alph{enuAlph}}

\numberwithin{equation}{section}
\renewcommand{\theequation}{\thesection.\arabic{equation}}


\theoremstyle{plain}
  \newtheorem{theorem}[equation]{Theorem}
  \newtheorem{corollary}[equation]{Corollary}
  \newtheorem{lemma}[equation]{Lemma}
  \newtheorem{mainlemma}[equation]{Main Lemma}
  \newtheorem*{mainthm}{Main Theorem}
  \newtheorem{prop}[equation]{Proposition}
  \newtheorem{clm}[equation]{Claim}
  \newtheorem{subclm}[equation]{Subclaim}
  \newtheorem{fact}[equation]{Fact}
  \newtheorem{exer}[equation]{Exercise}
  \newtheorem{question}[equation]{Question}
  \newtheorem{aim}[equation]{Aim}
  \newtheorem{problem}[equation]{Problem}
  \newtheorem{conjecture}[equation]{Conjecture}
  \newtheorem{assumption}[equation]{Assumption}
    \newtheorem{hopethm}[equation]{Hopeful Theorem}
    \newtheorem{challenging}[enuAlph]{Main challenging}
    \newtheorem{hopele}[equation]{Hopeful Lemma}
    \newtheorem{discussion}[equation]{Discussion}
  \newtheorem*{thm}{Theorem}
  \newtheorem{teorema}[enuAlph]{Theorem}
  \newtheorem*{corolario}{Corollary}
\theoremstyle{definition}
  \newtheorem{definition}[equation]{Definition}
  \newtheorem{example}[equation]{Example}
  \newtheorem{remark}[equation]{Remark}
  \newtheorem{notation}[equation]{Notation}
  \newtheorem{context}[equation]{Context}

  \newtheorem*{defi}{Definition}
  \newtheorem*{acknowledgements}{Acknowledgements}

\def\sectionautorefname{Section}
\def\subsectionautorefname{Subsection}


\begin{abstract}
For each function $f\in {}^\omega\omega$ diverging to infinity, we construct a directed scheme of $\sigma$-ideals $\vec{\mathcal{N}}^f=\langle\mathcal{N}_I^f\colon I\in\mathbb{I}\rangle$ on the Cantor space whose intersection is the null-additive ideal $\mathcal{N\!A}$. By establishing connections with density ideals and localization cardinals, we show that the additivity and cofinality of each proper ideal $\mathcal{N}_I^f$ coincide with those of the null ideal, and characterize the minimum of their uniformity numbers and the supremum of their covering numbers. Furthermore, we show that the cofinality of $\mathcal{N\!A}$ can be strictly below the continuum and establish the simultaneous separation of the four cardinal characteristics of all proper ideals in both the null-additive and meager-additive directed schemes, as well as those of the meager ideal and the $\sigma$-ideal generated by closed null sets.
\end{abstract}
\maketitle


\makeatother

\section{Introduction}\label{s0}

The study of cardinal characteristics associated with ideals of small sets of reals often relies on representing these ideals as intersections of simpler families. A classical example is given by the Yorioka ideals~\cite{Yorioka}, a family $\seq{\Iwf_f}{f\in\baireinc}$ of ideals on the Cantor space with Borel bases, where $\baireinc$ denotes the set of increasing functions in $\baire$. The intersection of the Yorioka ideals is precisely the ideal $\SNwf$ of strong measure zero subsets of $\cantor$, that is,\[\SNwf=\bigcap_{f\in\baireinc}\Iwf_f,\] 
and $\Iwf_g\subseteq\Iwf_f$ whenever $f\leq^*g$, where $\leq^*$ means $\exists m<\omega\,\forall  n\geq m\,(f(n)\leq g(n))$. These ideals have played an important role in the study of the cardinal characteristics of $\SNwf$. In particular, they have been used to control its cofinality in forcing models~\cite{Yorioka,CM,cardona2020,CMR,CM23}, as well as to investigate its additivity~\cite{BCM2}.

In~\cite{CMR3}, we generalized this approach by introducing the notion of a \emph{directed scheme of ideals}. The motivation was to develop a general framework for studying the cardinal characteristics of ideals that can be represented as intersections of simpler definable ideals.
Within this framework, we established several results relating the cardinal characteristics of the intersection to those of the individual ideals in the scheme and to the cofinality of the underlying directed preorder. In particular, we obtained a characterization of the uniformity of the intersection, lower bounds for its
additivity and covering numbers, and upper bounds for its covering and cofinality numbers. We review the relevant terminology and results in \autoref{sec:prelim}.

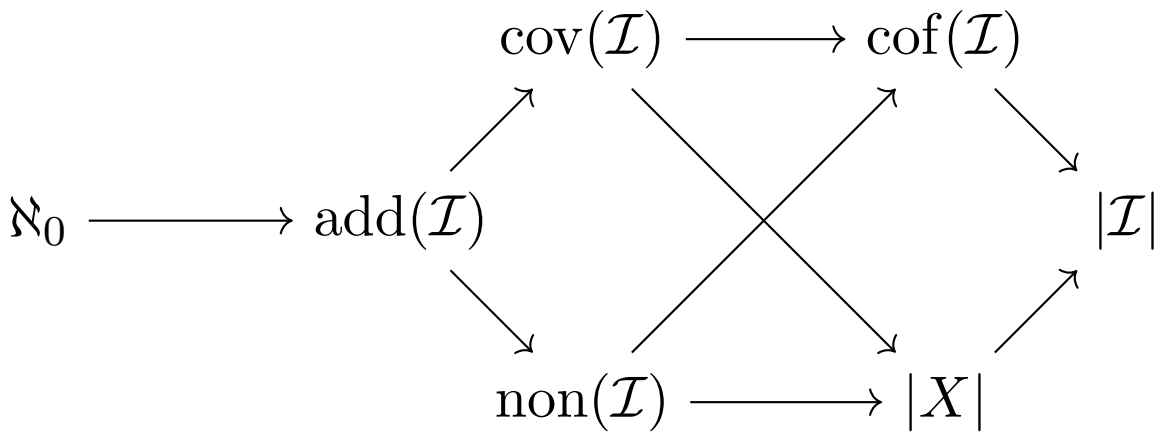
\begin{figure}[ht!]
\centering
\begin{tikzpicture}[scale=1.2]
\small{
\node (azero) at (-1,1) {$\aleph_0$};
\node (addI) at (1,1) {$\add(\Iwf)$};
\node (covI) at (2,2) {$\cov(\Iwf)$};
\node (nonI) at (2,0) {$\non(\Iwf)$};
\node (cofI) at (4,2) {$\cof(\Iwf)$};
\node (sizX) at (4,0) {$|X|$};
\node (sizI) at (5,1) {$|\Iwf|$};

\draw (azero) edge[->] (addI);
\draw (addI) edge[->] (covI);
\draw (addI) edge[->] (nonI);
\draw (covI) edge[->] (sizX);
\draw (nonI) edge[->] (sizX);
\draw (covI) edge[->] (cofI);
\draw (nonI) edge[->] (cofI);
\draw (sizX) edge[->] (sizI);
\draw (cofI) edge[->] (sizI);
}
\end{tikzpicture}
\caption{Diagram of the cardinal characteristics associated with $\Iwf$. An arrow  $\mathfrak x\rightarrow\mathfrak y$ means that (provably in ZFC) 
    $\mathfrak x\le\mathfrak y$.}
\label{diag:idealI}
\end{figure}

Recall that, for a proper ideal $\Iwf$ on a set $X$ containing all singletons, the four cardinal characteristics
associated with $\Iwf$ are defined as follows: 
\begin{align*}
 \add(\Iwf)&:=\min\set{|\Jwf|}{\Jwf\subseteq\Iwf\text{\ and } \bigcup\Jwf\notin\Iwf};\\
     \cov(\Iwf)&:=\min\set{|\Jwf|}{\Jwf\subseteq\Iwf\text{\ and }\bigcup\Jwf=X};\\
    \non(\Iwf)&:=\min\set{|A|}{A\subseteq X\text{\ and }A\notin\Iwf};\\
     \cof(\Iwf)&:=\min\set{|\Jwf|}{\Jwf\subseteq\Iwf\text{\ is cofinal in }\la\Iwf,\subseteq\ra}.   
\end{align*}
These cardinals are called \emph{additivity, covering, uniformity, and cofinality of $\Iwf$}, respectively. The relationship between the cardinals defined above is illustrated in \autoref{diag:idealI}.

In~\cite{CMR3}, we applied our framework to the meager-additive ideal $\MAwf$, constructing a directed scheme $\vec{\Mwf}=\seq{\Mwf_I}{I\in\Ior}$, where $\Ior$ is the set of partitions of $\omega$ into consecutive non-empty finite intervals, endowed with a directed preorder $\sqsubseteq$  defined by $I\sqsubseteq J$ iff $\forall^\infty n<\omega\,\exists k<\omega\, (I_k\subseteq J_n)$. In particular, we obtained
\[
\MAwf=\bigcap_{I\in\Ior}\Mwf_I.
\]
The study of these ideals also yielded new characterizations of the additivity and cofinality numbers of the meager ideal $\Mwf$, as stated below.
Here $\bfrak$ and $\dfrak$ denote the bounding and dominating numbers of $\la\omega^\omega,\leq^*\ra$, respectively.

\begin{theorem}[{\cite[Thm.~11]{CMR3}}]\label{thm:intro-M-ch}
For every $I\in\Ior$,
\[
\begin{aligned}
\add(\Mwf_I)&=\add(\Mwf)
=\min\{\bfrak,\minnon(\vec{\Mwf})\},\\
\cof(\Mwf_I)&=\cof(\Mwf)
=\max\{\dfrak,\supcov(\vec{\Mwf})\}.
\end{aligned}
\]
\end{theorem}

The characterization of $\add(\Mwf)$ in the preceding theorem recovers Pawlikowski's identity $\add(\Mwf)=\min\{\bfrak,\non(\MAwf)\}$ from~\cite{paw85}, since the general theorem for
directed schemes yields $\non(\MAwf)=\minnon(\vec{\Mwf})$. 

The preceding results, together with the general bounds for directed schemes, yield the following estimate for the cofinality of $\MAwf$.

\begin{theorem}[{\cite[Cor.~12]{CMR3}}]\label{thm:intro-MA-bds}
In $\thzfc$, we have
\[
\add(\Mwf)\leq\add(\MAwf)
\text{ and }
\cof(\MAwf)\leq
\cov\left(
\left(
[\cof(\Mwf)]^{<\add(\Mwf)}
\right)^{\dfrak}
\right).
\]
\end{theorem}

We also obtained inequalities relating the cardinal characteristics of $\Mwf_I$ to those of the null ideal $\Nwf$ and the $\sigma$-ideal $\Ewf$ generated by
closed null subsets of $\cantor$. More precisely, the following holds.

\begin{theorem}[{\cite[Thm.~13]{CMR3}}]\label{thm:intro-MI-ch}
Let $I\in\Ior$.
\begin{enumerate}[label=\normalfont(\roman*)]
\item If\/ $\sum_{n<\omega}2^{-|I_n|}<\infty$, then $\non(\Mwf_I)\leq\non(\Ewf)$ and $\cov(\Ewf)\leq\cov(\Mwf_I)$.

\item If\/ $\sum_{n<\omega}2^{-|I_n|}=\infty$, then $\cov(\Nwf)\leq\non(\Mwf_I)$ and $\cov(\Mwf_I)\leq\non(\Nwf)$.
\end{enumerate}
\end{theorem}

Thanks to \autoref{thm:intro-MA-bds}, we could prove the consistency of $\cof(\MAwf)<\cfrak$ with $\thzfc$ in~\cite{CMR3}, as well as the consistency of $\cov(\NAwf)<\cfrak$. However, it was left open whether $\cof(\NAwf)<\cfrak$ is consistent with $\thzfc$ (see~\cite[Q.~61]{CMR3} and also~\cite[Prob.~5.5]{CMR2}).

The aim of the present paper is to develop a similar approach to the null-additive ideal. Our starting point is Shelah's combinatorial characterization of null-additive sets~\cite{shmn}, see \autoref{thm:shelah-NA-intro} in \autoref{sec:prelim}. For a fixed function $f\in\baire$
diverging to infinity, we strengthen the bound $|\varphi(n)|\leq f(n)$ in Shelah's characterization by requiring $|\varphi(n)|=o(f(n))$. This leads to a family of ideals on $\cantor$, denoted by
$\vec\Nwf^f=\seq{\Nwf_I^f}{I\in\Ior}$, whose intersection is precisely the null-additive ideal, that is,
\[
\NAwf=\bigcap_{I\in\Ior}\Nwf_I^f.
\]
To organize this family into a directed scheme of ideals, we introduce a refinement $\sqsubset^f$ of the usual preorder $\sqsubseteq$ on interval partitions such that
$\Nwf_J^f\subseteq\Nwf_I^f$ whenever $I\sqsubset^f J$. We show that $\la\Ior,\sqsubset^f\ra$ is a directed preorder and is Tukey equivalent to
$\la\Ior,\sqsubseteq\ra$. In particular, its bounding and dominating numbers coincide with $\bfrak$ and $\dfrak$, respectively.

The following result describes the ideals in this scheme and relates them to those of the directed scheme associated with $\MAwf$. 

\begin{teorema}\label{thm:main-ideals}
Let $f\in\baire$ be a function diverging to infinity. Then:
\begin{enumerate}[label=\rm(\alph*)]
    \item For every $I\in\Ior$, $\Nwf_I^f$ is a $\sigma$-ideal. 
    
     \item For every $I\in\Ior$, if\/ $\displaystyle \limsup_{n\to\infty}\frac{2^{|I_n|}}{f(n)}>0$, then $\Nwf_I^f\subseteq\Ewf$. Otherwise, $\Nwf_I^f=\Pwf(\cantor)$.

    \item For every $I\in\Ior$, there is some $J\in\Ior$, coarser than $I$, such that $I\sqsubset^f J$ and $\Nwf_J^f\subseteq\Nwf_I^f\cap\Mwf_I$.
\end{enumerate}
\end{teorema}

The proof of this theorem, as well as the construction and analysis of the directed preorder $\sqsubset^f$, is developed in \autoref{sec:s2}.

We next investigate the cardinal characteristics of the ideals $\Nwf_I^f$ and derive bounds for those of the null-additive ideal. The connection with localization relational systems allows us to characterize the uniformity and covering numbers associated with this scheme, while the theory of density ideals on $\omega$ provides the exact values of the additivity and cofinality numbers of its proper ideals.

For $h\in\baire$ diverging to infinity, define
\[
\minLc:=\min\set{\blc_{b,h}}{b\in{}^\omega(\omega\menos\{0\})}\text{\ and\ }\supLc:=\sup\set{\dlc_{b,h}}{b\in{}^\omega(\omega\menos\{0\})},
\]
where $\blc_{b,h}$ and $\dlc_{b,h}$ are the localization cardinals associated with $b$ and $h$ (see \autoref{defloc}). These two cardinals do not depend on the choice of $h$ (see e.g.~\cite{CMlocalc}).

\begin{teorema}\label{thm:main-cardinals}
Let $f\in\baire$ be a function diverging to infinity. Then:
\begin{enumerate}[label=\rm(\alph*)]
    \item\label{thm:main-cardinals-1} For every $I\in\Ior$ satisfying
    $\displaystyle
    \limsup_{n\to\infty}\frac{2^{|I_n|}}{f(n)}>0,
    $ 
    we have
    \begin{enumerate}[label=\rm(\roman*)]
        \item\label{thm:main-cardinals-1i} $\add(\Nwf_I^f)=\add(\Nwf)$ and $\cof(\Nwf_I^f)=\cof(\Nwf)$;
        \item $\minLc\leq\non(\Nwf_I^f)\leq\non(\Ewf)$ and $\cov(\Ewf)\leq\cov(\Nwf_I^f)\leq\supLc$.
    \end{enumerate}

    \item $\minnon(\vec\Nwf^f)=\minLc$ and $\supcov(\vec\Nwf^f)=\supLc$.

    \item $\non(\NAwf)=\minLc$ and $\supLc\leq\cov(\NAwf)$. Moreover, $\supcov(\vec\Mwf)\leq\supLc$ and $\non(\NAwf)\leq\non(\MAwf)$.

    \item Whenever $\displaystyle
    \limsup_{n\to\infty}\frac{2^{|I_n|}}{f(n)}=\infty$, $\minLc\leq \cov(\Nwf^f_I)$ and $\non(\Nwf^f_I) \leq \supLc$.

    \item $\add(\Nwf)\leq\add(\NAwf)$ and
    \[
    \cof(\NAwf)\leq\cov\left(\left([\cof(\Nwf)]^{<\add(\Nwf)}\right)^{\dfrak}\right).
    \]
\end{enumerate}
\end{teorema}

Pawlikowski~\cite {paw85} already obtained the equality $\non(\NAwf)=\minLc$ indicated the preceding theorem. Here we recover it from the directed scheme $\vec\Nwf^f$. On the other hand, the equalities in~\ref{thm:main-cardinals-1}~\ref{thm:main-cardinals-1i}, which follow from the connection with density ideals and results of Hern\'andez-Hern\'andez and Hru\v{s}\'ak~\cite{HHH}, provide the corresponding characterization for the null ideal analogous to that for the meager ideal in \autoref{thm:intro-M-ch}. The proof of \autoref{thm:main-cardinals} is developed in \autoref{sec:char}.

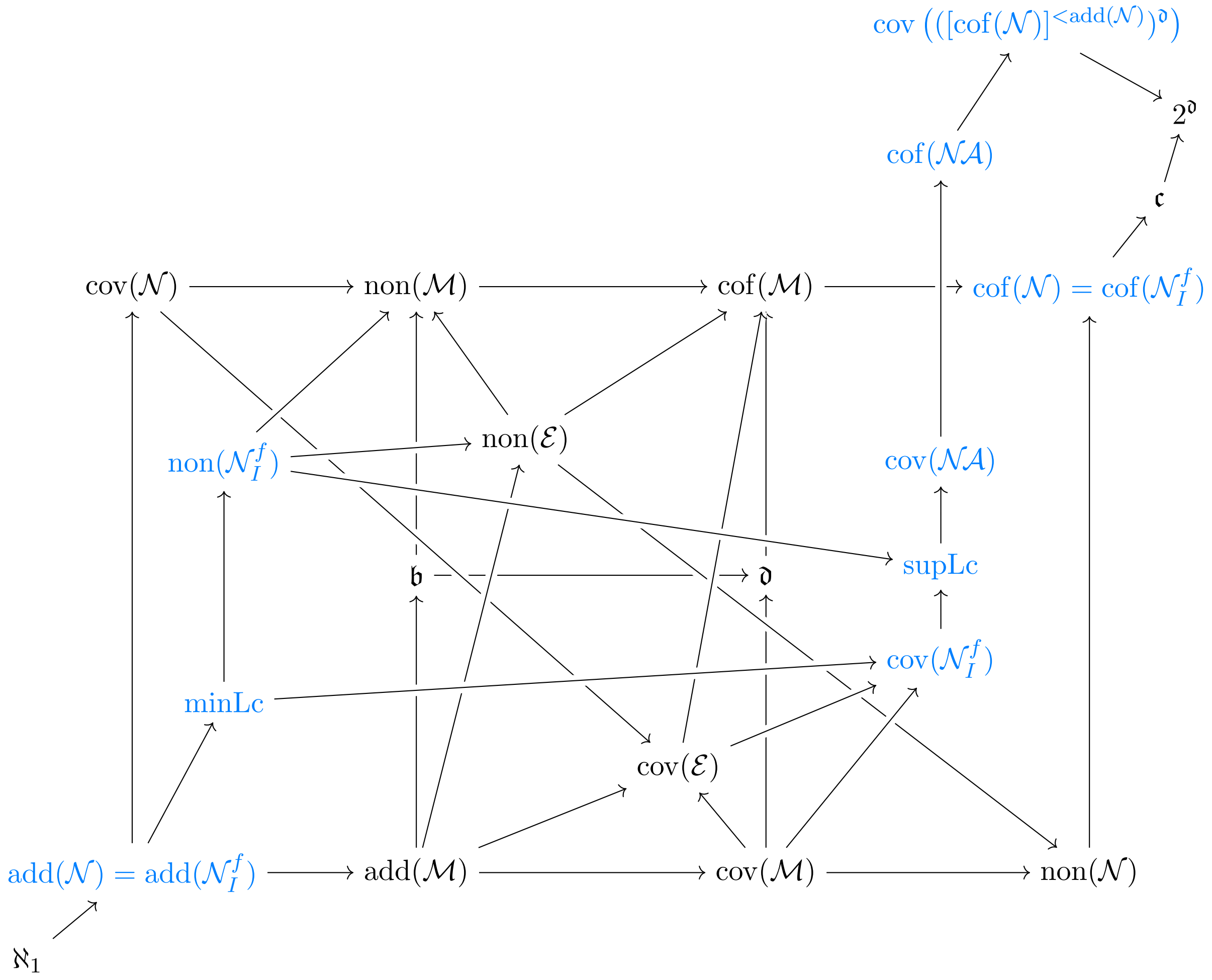
\begin{figure}[ht]
\centering
\begin{tikzpicture}[scale=1.15]
\small{
\node (aleph1) at (-1.45,1.3) {$\aleph_1$};
\node (addn) at (-0.25,2.3){\dodger{$\add(\Nwf)=\add(\Nwf_I^f)$}};
\node (covn) at (-0.25,9){$\cov(\Nwf)$};
\node (nonn) at (10.7,2.3) {$\non(\Nwf)$};
\node (cfn) at (10.7,9) {\dodger{$\cof(\Nwf)=\cof(\Nwf_I^f)$}};
\node (addm) at (3,2.3) {$\add(\Mwf)$};
\node (covm) at (7,2.3) {$\cov(\Mwf)$};
\node (nonm) at (3,9) {$\non(\Mwf)$};
\node (cfm) at (7,9) {$\cof(\Mwf)$};
\node (b) at (3,5.7) {$\bfrak$};
\node (d) at (7,5.7) {$\dfrak$};
\node (cove) at (6,3.5) {$\cov(\Ewf)$};
\node (none) at (4.25,7.25) {$\non(\Ewf)$};
\node (c) at (11.5,10) {$\cfrak$};

\node (nonmin) at (0.8,4.25) {\dodger{$\minLc$}};
\node (nonnIf) at (0.8, 7){\dodger{$\non(\Nwf_I^f)$}};
\node (covnIf) at (9,4.75) {\dodger{$\cov(\Nwf_I^f)$}};
\node (covna) at (9,7) {\dodger{$\cov(\NAwf)$}};
\node (supLc) at (9,5.8) {\dodger{$\supLc$}};
\node (cofna) at (9,10.5) {\dodger{$\cof(\NAwf)$}};
\node (uppercofna) at (10,12) {\dodger{$\cov\left(([\cof(\Nwf)]^{<\add(\Nwf)})^\dfrak\right)$}};
\node (2d) at (11.8,11) {$2^\dfrak$};

 \draw (aleph1) edge[->] (addn);
  \draw(addn) edge[->] (covn)
      (covn) edge [->] (nonm)
      (covm) edge [->] (nonn)
      (nonm)edge [->] (cfm)
      (cfm)edge [->] (cfn)
      (cfn) edge[->] (c);

\draw
   (addn) edge [->]  (addm)
   (addm) edge [->]  (covm)
   (nonn) edge [->]  (cfn);
\draw (addm) edge [->] (b)
      (b)  edge [->] (nonm);
\draw (covm) edge [->] (d)
      (d)  edge[->] (cfm);
\draw (b) edge [->] (d);

\draw (none) edge[line width=.15cm,white,-]  (nonn);
\draw (none) edge [->]  (nonn);
\draw (none) edge [->]  (nonm);
\draw (none) edge [->]  (cfm);
\draw (cove) edge [<-]  (covm);
\draw (cove) edge [<-]  (addm);

\draw  (cove) edge[line width=.15cm,white,-] (covn);
\draw  (cove) edge [<-]  (covn);

\draw  (cove) edge[line width=.15cm,white,-] (cfm);
\draw  (cove) edge [->]  (cfm);

\draw  (addm) edge[line width=.15cm,white,-] (none);
\draw  (addm) edge [->]  (none);


\draw (addn) edge[->] (nonmin);
\draw (nonmin) edge[->] (nonnIf);

\draw (nonnIf) edge[line width=.15cm,white,-]  (nonm);
\draw (nonnIf) edge[->] (nonm);

\draw (nonnIf) edge[line width=.15cm,white,-]  (none);
\draw (nonnIf) edge[->] (none);

\draw (nonmin) edge[line width=.15cm,white,-]  (covnIf);
\draw (nonmin) edge[->] (covnIf);

\draw (covnIf) edge[->] (supLc);
\draw (supLc) edge[->] (covna);

\draw (covna) edge[line width=.15cm,white,-]  (cofna);
\draw (covna) edge [->]  (cofna);

\draw (cofna) edge [->]  (uppercofna);
\draw (uppercofna) edge [->]  (2d);
\draw (c) edge [->]  (2d);

\draw (covnIf) edge[line width=.15cm,white,-]  (covm);
\draw (covnIf) edge[<-] (covm);

\draw (covnIf) edge[line width=.15cm,white,-]  (cove);
\draw (covnIf) edge[<-] (cove);


\draw (nonnIf) edge[line width=.15cm,white,-]  (supLc);
\draw (nonnIf) edge[->] (supLc);


}
\end{tikzpicture}
\caption{An extension of Cicho\'n's diagram including the cardinal characteristics associated with $\vec\Nwf^f$ and $\NAwf$. Recall that $\add(\Ewf)=\add(\Mwf)$ and $\cof(\Ewf)=\cof(\Mwf)$, due to Bartoszy\'nski and Shelah~\cite{BS1992}. Also $\minLc=\non(\NAwf)=\minnon(\vec\Nwf^f)$ and $\supLc=\supcov(\vec\Nwf^f)$. The equalities and inequalities involving the cardinal characteristics of $\Nwf_I^f$ are stated under the assumption that $\limsup_{n\to\infty}2^{|I_n|}/f(n)>0$, but $\minLc\leq\cov(\Nwf^f_I)$ and $\non(\Nwf^f_I) \leq \supLc$ require $\limsup_{n\to\infty}2^{|I_n|}/f(n) = \infty$.}
\label{cichonext}
\end{figure}

\autoref{cichonext} illustrates how the cardinal characteristics of $\Nwf_I^f$ and $\NAwf$ fit into Cicho\'n's diagram, summarizing the inequalities established in this paper together with the classical ones.

The upper bound for $\cof(\NAwf)$ in \autoref{thm:main-cardinals} can be used to obtain a forcing model in which the cofinality of the null-additive ideal is strictly below the continuum. This answers part of \cite[Q.~61]{CMR3}.

\begin{teorema}\label{thm:main-cons-cofNA}
It is consistent with $\thzfc$ that $\cof(\NAwf)<\cfrak$.
\end{teorema}

We also ask in~\cite{CMR3} whether the cofinalities of $\NAwf$ and $\MAwf$ are consistently larger than the continuum. We solved this problem in the positive and plan to present its proof (and theory around it) in a sequent paper.

Furthermore, we investigate the possibility of simultaneously separating the four cardinal characteristics of the ideals $\Nwf_I^f$.
In analogy with the corresponding consistency results for $\vec\Mwf$ in~\cite{CMR3}, we use a matrix iteration construction
to obtain such a separation for the ideals in both directed schemes $\vec\Nwf^f$ and $\vec\Mwf$, as well as for the ideals
$\Ewf$ and $\Mwf$. The separation of the four cardinal characteristics of the latter two ideals was previously obtained
in~\cite{Car23} and~\cite{BCM}, respectively. More precisely, we prove the following.

\begin{teorema}\label{thm:main-cons-four}
There is a ccc poset forcing $
\add(\Iwf)<\non(\Iwf)<\cov(\Iwf)<\cof(\Iwf)
$ 
for every ideal
\[
\Iwf\in\{\Mwf,\Ewf\}\cup\{\Mwf_I:I\in\Ior\}
\cup\set{\Nwf_I^f}{I\in\Ior,\ f\to\infty,\ \cantor\notin\Nwf_I^f},
\]
\end{teorema}

The consistency results are discussed in \autoref{sec:cons}. 

\section{Notation and review of directed schemes}
\label{sec:prelim}

We recall the terminology concerning relational systems and Tukey connections used throughout the paper. We follow~\cite{Vojtas,blass}, see also the upcoming~\cite{MGKS}.

 A \emph{relational system} is a triple $\Rbf=\la X, Y, \sqsubset\ra$ where $X$ and $Y$ are non-empty sets and ${\sqsubset} \subseteq X\times Y$ is a relation. 
\begin{enumerate}[label=(\arabic*)]
    \item A set $F\subseteq X$ is \emph{$\Rbf$-bounded} if $\exists\, y\in Y\ \forall\, x\in F\colon x \sqsubset y$. 
    \item A set $E\subseteq Y$ is \emph{$\Rbf$-dominating} if $\forall\, x\in X\ \exists\, y\in E\colon x \sqsubset y$. 
\end{enumerate}
The cardinal characteristics associated with this relational system are:
\begin{align*}
\bfrak(\Rbf)&:=\min\{|F|\colon  F\subseteq X  \text{ is }\Rbf\text{-unbounded}\}.\\
\dfrak(\Rbf)&:=\min\{|D|\colon  D\subseteq Y \text{ is } \Rbf\text{-dominating}\}.
\end{align*}
These are called the \emph{bounding} and \emph{dominating} numbers of $\Rbf$, respectively.

The \emph{dual of $\Rbf$} is the relational system $\Rbf^\perp := \la Y,X,\sqsubset^\perp\ra$ where $y \sqsubset^\perp x$ means $x \not\sqsubset y$. Note that $\bfrak(\Rbf^\perp) = \dfrak(\Rbf)$ and $\dfrak(\Rbf^\perp) = \bfrak(\Rbf)$.

Every preorder $\langle P,\le\rangle$ may be regarded as the relational system $\langle P,P,\le\rangle$, which we simply denote by $P$ when the order is clear from the context. In this setting, the cardinal $\dfrak(P)$ coincides with the usual cofinality of $P$ and is denoted by $\cof(P)$. The directed preorders introduced below play a central role throughout this paper.

\begin{example}
We consider the directed preorders $\la\baire,\leq^*\ra$ and $\la\Ior,\sqsubseteq\ra$, introduced in \autoref{s0}, as relational systems. Recall that $\bfrak=\bfrak(\baire)$ and
$\dfrak=\dfrak(\baire)$ are the classical bounding and dominating numbers, respectively. It is well known that $\la\Ior,\sqsubseteq\ra\eqT
\la\baire,\leq^*\ra$. Therefore, $\bfrak(\Ior)=\bfrak$ and $\dfrak(\Ior)=\dfrak$ (see \cite{blass} and \cite[Lem.~2.2]{CMR}). 
\end{example}

\begin{example}\label{exa:c2}
Let $\Iwf$ be an ideal on $X$ containing $[X]^{<\aleph_0}$. As a relational system, $\Iwf$ is the partial order $\la\Iwf,\subseteq\ra$, which is directed. Another relational system associated with $\Iwf$ is $\Cv_\Iwf:=\la X,\Iwf,\in\ra$. These relational systems produce the cardinal characteristics associated with $\Iwf$:
\begin{align*}
    \bfrak(\Iwf) & =\add(\Iwf), &
    \dfrak(\Iwf) & =\cof(\Iwf),\\
    \bfrak(\Cv_\Iwf) & =\non(\Iwf), &
    \dfrak(\Cv_\Iwf) & =\cov(\Iwf).
\end{align*}
\end{example}

For relational systems $\Rbf=\la X,Y,\sqsubset\ra$ and $\Rbf'=\la X',Y',\sqsubset'\ra$,  a pair $(\Psi_-,\Psi_+)$ is a \emph{Tukey connection from $\Rbf$ into $\Rbf'$} if 
$\Psi_-\colon X\to X'$ and $\Psi_+\colon Y'\to Y$ are functions satisfying  
 \[\forall\, x\in X\ \forall\, y'\in Y'\colon \Psi_-(x) \sqsubset' y' \Rightarrow x \sqsubset \Psi_+(y').\] 
 We say that $\Rbf$ is \emph{Tukey below} $\Rbf'$, denoted by $\Rbf\leqT\Rbf'$, if there is a Tukey connection from $\Rbf$ into $\Rbf'$, and we 
 say that $\Rbf$ and $\Rbf'$ are \emph{Tukey equivalent}, denoted by $\Rbf\eqT\Rbf'$, if $\Rbf\leqT\Rbf'$ and $\Rbf'\leqT\Rbf$. It is well-known that $\Rbf\leqT\Rbf'$ implies $(\Rbf')^\perp \leqT \Rbf^\perp$, $\bfrak(\Rbf')\leq\bfrak(\Rbf)$ and $\dfrak(\Rbf)\leq\dfrak(\Rbf')$. Hence, $\Rbf\eqT\Rbf'$ implies $\bfrak(\Rbf')=\bfrak(\Rbf)$ and $\dfrak(\Rbf)=\dfrak(\Rbf')$. 

\begin{definition}\label{def:idpow}
Let $w$ be a set and
let $\Rbf_i = \la X_i,Y_i,\sqsubset_i\ra$ be a relational system for any $i\in w$. 
Define the \emph{product relational system}
\[\prod_{i\in w} \Rbf_i = \Big\la\prod_{i\in w}X_i,\prod_{i\in w}Y_i,\sqsubset\Big\ra,\]
where $x \sqsubset y$ iff $x_i \sqsubset_i y_i$ for all $i\in w$. 
When all $\Rbf_i$ are the same $\Rbf$, we denote the product by ${}^w\Rbf$ and call it a 
\emph{power of\/ $\Rbf$.}

Given an ideal $\Iwf$ on $X$, define $\Iwf^{(w)}$ as the ideal on ${}^w X$ generated by the sets of the form $\prod_{i\in w}A_i$ with $\seq{A_i}{i\in w}\in{}^w\Iwf$. Denote $\add({}^w\Iwf):=\bfrak(\Iwf^{(w)})$, $\cof({}^w\Iwf):=\dfrak(\Iwf^{(w)})$, $\non({}^w\Iwf):=\bfrak(\Cv_{\Iwf^{(w)}})$ and $\cov({}^w\Iwf):=\dfrak(\Cv_{\Iwf^{(w)}})$. 
\end{definition}

By~\cite[Fact 3.9]{CM23}, we have
\[\bfrak\left(\prod_{i\in w} \Rbf_i\right) = \min_{i\in w}\bfrak(\Rbf_i) \text{ and } \sup_{i\in w}\dfrak(\Rbf_i)\leq \dfrak\left(\prod_{i\in w} \Rbf_i\right) \leq \prod_{i\in w} \dfrak(\Rbf_i).\]
As a consequence:
\begin{fact}[{\cite[Fact 3.15]{CM23}}]\label{fct:idpow}
Let $w$ be a set and let $\Iwf$ be an ideal on $X$. Then:
\begin{enumerate}[label=\rm (\alph*)]
    \item ${}^w\Iwf\eqT\Iwf^{(w)}$. 
    
    \item ${}^w\Cv_\Iwf\eqT\Cv_{\Iwf^{(w)}}$.
    
    \item $\add({}^w\Iwf)=\add(\Iwf)$ and $\non({}^w\Iwf)=\non(\Iwf)$.
    
    \item $\cov(\Iwf)\leq\cov({}^w\Iwf)\leq \cov(\Iwf)^{|w|}$ and $\cof(\Iwf)\leq\cof({}^w\Iwf)\leq \cof(\Iwf)^{|w|}$.
\end{enumerate}
\end{fact}

We now recall the framework developed in~\cite{CMR3} for studying these characteristics when an ideal is represented as the intersection of a directed family of ideals.
Recall that a preorder is a set equipped with a reflexive and transitive relation, and that it is directed if any two elements have a common upper bound. 

\begin{definition}\label{def:ds}
Let $X$ be a set and let $S$ be a directed preorder. We say that a sequence $\vec\Iwf=\seq{\Iwf_s}{s\in S}$ of ideals on $X$ is a \emph{directed scheme of ideals on $X$} if $\Iwf_{s'}\subseteq \Iwf_s$ whether $s\leq s'$. Put $\vec{\Iwf}^*=\bigcap_{s\in S}\Iwf_s$, which we simply abbreviate $\Iwf^*$ when clear from the context. 

These directed schemes of ideals motivate the study of the cardinals associated with $\Iwf_s$. Moreover, for a directed scheme $\vec{\Iwf}$, we associate the following cardinal characteristics:
\begin{align*}
    \minadd(\vec{\Iwf}) & := \min_{s\in S}\add(\Iwf_s), & \supadd(\vec{\Iwf}) & := \sup_{s\in S}\add(\Iwf_s),\\
    \mincov(\vec{\Iwf}) & := \min_{s\in S}\cov(\Iwf_s), & \supcov(\vec{\Iwf}) & := \sup_{s\in S}\cov(\Iwf_s),\\
    \minnon(\vec{\Iwf}) & := \min_{s\in S}\non(\Iwf_s), & \supnon(\vec{\Iwf}) & := \sup_{s\in S}\non(\Iwf_s),\\
    \mincof(\vec{\Iwf}) & := \min_{s\in S}\cof(\Iwf_s). & \supcof(\vec{\Iwf}) & := \sup_{s\in S}\cof(\Iwf_s).
\end{align*}
\end{definition}

The following theorem summarizes the general bounds for the cardinal characteristics of $\Iwf^*$ established in~\cite{CMR3}.

\begin{theorem}\label{lem:c0}
Let $X$ be a set, $S$ a directed preorder and $D\subseteq S$ cofinal in $S$.  Assume that $\vec\Iwf = \seq{\Iwf_s}{s\in S}$ is a directed scheme of ideals on $X$. Then
\begin{enumerate}[label=\rm(\arabic*)]
    \item\label{lem:c0:1} If $s\leq s'$, then $\Cv_{\Iwf_s}\leqT\Cv_{\Iwf_{s'}}\leqT \Cv_{\Iwf^*}$. 
    \item\label{lem:c0:1.5} $\Cv_{\Iwf^*}\leqT \prod_{s\in D}\Cv_{\Iwf_s}$.
    \item\label{lem:c0:2} $\supcov(\vec{\Iwf})\leq\cov(\Iwf^*) \leq \dfrak\left(\prod_{s\in D}\Cv_{\Iwf_s}\right)$ and $\non(\Iwf^*)=\minnon(\vec{\Iwf})$
\end{enumerate}
\end{theorem}

We now look at the additivity and cofinality numbers. 

\begin{theorem}\label{thm:c1}
Let $\vec\Iwf = \seq{\Iwf_s}{s\in S}$ be a directed scheme of ideals on $X$.  Then, for any cofinal $D\subseteq S$, 
\[\Iwf^*\leqT\prod_{s\in D}\Iwf_s\leqT\prod_{s\in D}\Cv_{[\cof(\Iwf_s)]^{<\add(\Iwf_s)}}\leqT\Cv^{D}_{[\supcof(\vec\Iwf)]^{<\minadd(\vec\Iwf)}}.\] 
As a consequence, 
\[\minadd(\vec{\Iwf})\leq\add(\Iwf^*)\] 
and, whenever $D$ is a witness of $\cof(S)$, 
\[\cof(\Iwf^*)\leq\dfrak\left(\prod_{s\in D}\Iwf_s\right)\leq\cov\left(\left([\supcof(\vec\Iwf)]^{<\minadd(\vec\Iwf)}\right)^{\cof(S)}\right).\]
\end{theorem}



Throughout this paper, $\mu$ denotes the Lebesgue measure on $\cantor$, that is, the product measure
of the uniform measure on $2=\{0,1\}$.

We regard $\cantor$ as a group under coordinatewise addition modulo $2$. For $X,Y\subseteq\cantor$, write $X+Y:=\set{x+y}{x\in X\text{ and }y\in Y}$. Given an ideal $\Iwf$ on $\cantor$, we are interested in those sets whose addition to any member of $\Iwf$ preserves membership in $\Iwf$. This leads to the following definition.

\begin{definition}\label{def:intro-additive}
Let $\Iwf$ be an ideal on $\cantor$. 
\begin{enumerate}
    \item $\Iwf$ is  \emph{translation invariant} if $A+x\in\Iwf$ for each $A\in\Iwf$ and $x\in\cantor$
    \item A set $X\subseteq\cantor$ is called \emph{$\Iwf$-additive} if $X+A\in\Iwf$ for every $A\in\Iwf$. The family of all such sets
is denoted by $\IAwf$. Notice that $\IAwf$ is a ($\sigma$-)ideal and $\IAwf\subseteq\Iwf$ when $\Iwf$ is a translation invariant ($\sigma$-)ideal. 
     \item The members of $\MAwf$ are called \emph{meager-additive}, while those in $\NAwf$ are called \emph{null-additive}.
\end{enumerate}
\end{definition}

The cardinal characteristics of these additive ideals satisfy the following inequalities:
\begin{align*}
    \add(\Iwf) & \leq\add(\IAwf), &
    \non(\IAwf) & \leq\non(\Iwf), &
    \cov(\Iwf) & \leq\cov(\IAwf).    
\end{align*}




The ideals $\MAwf$ and $\NAwf$ admit several combinatorial characterizations (see~\cite{paw85,BJ,shmn,zin}). Shelah~\cite{shmn} proved that every null-additive
set is meager-additive, while Zindulka~\cite{zin} showed that the meager-additive sets coincide with the $\Ewf$-additive sets, that is, $\NAwf\subseteq\MAwf=\EAwf$.

For the null-additive ideal, the combinatorial characterization due to Shelah plays a role analogous to that of the preceding representation of $\MAwf$. It provides the starting point for
the directed scheme constructed in this paper.

\begin{theorem}[{\cite[Thm.~13]{shmn}, see also~\cite[Thm.~2.1]{CMR2}}]\label{thm:shelah-NA-intro}
Let $f\in\baire$ be a function diverging to infinity. For $X\subseteq\cantor$, $X\in\NAwf$ iff for all $I=\seq{I_n}{n\in\omega}\in\Ior$ there is some $\varphi\in\prod_{n\in \omega}\pts({}^{I_n}2)$ such that $\forall n\in \omega\colon |\varphi(n)|\leq f(n)$ and $X\subseteq [\varphi]_*$,  where \[
[\varphi]_*:=\set{x\in\cantor}{\forall^{\infty} n\in \omega\colon x{\upharpoonright}I_n\in \varphi(n)}.
\]
\end{theorem}

\section{Directed scheme for the null additive ideal}\label{sec:s2}

In this section, we construct and study a directed scheme of ideals $\vec\Nwf^f=\seq{\Nwf_I^f}{I\in\Ior}$ whose intersection is the null-additive ideal \[\NAwf=\bigcap_{I\in\Ior}\Nwf_I^f.\]

We begin by constructing a new ideal related to $\NAwf$ using Shelah's characterization in~\autoref{thm:shelah-NA-intro}. In that characterization, the widths of the slaloms are bounded by a function $f\in\baire$ diverging to infinity. Here we consider slaloms whose widths are $o(f(n))$. 

\begin{definition}
Let $I \in \Ior$. For a fixed $f \in \baire$ such that $f \to \infty$ let
\begin{align*}
  \Swf_{o(f)}^I &= \largeset{\varphi \in \prod_{n < \omega} [2^{I_n}]^{<\aleph_0}}{\lim_{n \to \infty} \frac{|\varphi(n)|}{f(n)} = 0},\\ 
  \Nwf_I^f &= \set{X \subseteq \cantor }{ \exists \varphi \in \mathcal{S}_{o(f)}^I\colon X \subseteq [\varphi]_*}.
\end{align*}
Also denote $\vec\Nwf^f=\seq{\Nwf_I^f}{I\in\Ior}$. 
\end{definition}

We now aim to prove that $\vec{\Nwf}^f$ is a directed scheme of ideals. The first step is to show that, for each fixed partition $I\in\Ior$, $\Nwf_I^f$ is a $\sigma$-ideal. We also characterize when this ideal is proper (that is, when $\cantor\notin\Nwf^f_I$). For this purpose, we first record a simple fact about inclusions between sets of the form $[\varphi]_*$.

\begin{notation}
    Let $\seq{b(n)}{n<\omega}$ be a sequence of non-empty sets. 
    \begin{enumerate}[label = \normalfont (\arabic*)]
        \item $\prod b := \prod_{n<\omega} b(n)$.
        \item For two functions $x$ and $y$ with domain $\omega$, $x\in^* y$ means that $x(n)\in y(n)$ for all but finitely many $n<\omega$.
        \item For $\varphi\in\prod_{n<\omega}\pts(b(n))$, $[\varphi]_*:=\set{x\in\prod b}{x\in^* \varphi}$. In the case that $b(n)={}^{I_n}2$ for some $I\in\Ior$, we often use $[\varphi]_*:=\set{x\in\cantor}{\forall^{\infty} n\in \omega\colon x{\upharpoonright}I_n\in \varphi(n)}$ as in \autoref{thm:shelah-NA-intro}, which is justified by the natural bijection between $\cantor$ and $\prod_{n<\omega} {}^{I_n}2$. 
    \end{enumerate}
\end{notation}

\begin{fact}\label{fact:slalom-inclusion}
Let $\seq{b(n)}{n<\omega}$ be a sequence of non-empty sets and $\varphi,\psi\in\prod_{n<\omega}\pts(b(n))$. Then:
\begin{enumerate}[label = \normalfont (\alph*)]
    \item\label{fsli1} $[\varphi]_*=\emptyset$ iff\/ $\exists^\infty n<\omega\, (\varphi(n)=\emptyset)$.

    \item\label{fsli2} $[\varphi]_* \subseteq [\psi]_*$ iff either $[\varphi]_*=\emptyset$ or $\forall^\infty n<\omega\, (\varphi(n)\subseteq \psi(n))$. 

    \item\label{fsli3} $[\varphi]_* = [\psi]_*$ iff either $[\varphi]_*= [\psi]_*= \emptyset$ or $\forall^\infty n<\omega\, (\varphi(n)= \psi(n))$. 
\end{enumerate}
\end{fact}

\begin{proof}
Property~\ref{fsli1} is not hard to show and~\ref{fsli3} is a consequence of~\ref{fsli2}. We show the non-trivial direction of~\ref{fsli2}.
Assume that $\varphi(n)\neq\emptyset$ for all but finitely many $n<\omega$ and that $A:=\set{n<\omega}{\varphi(n)\nsubseteq\psi(n)}$ is infinite. 
For each $n<\omega$, pick $x(n)\in b(n)$ according to the following cases:
\begin{align*}
    & x(n)\in \varphi(n)\smallsetminus \psi(n) && \text{if $n\in A$,}\\
    & x(n)\in \varphi(n) && \text{if $\varphi(n)\neq\emptyset$ and $n\notin A$,}\\
    & x(n)\in b(n) && \text{otherwise.}
\end{align*}
This defines an $x\in\prod b$ such that $x\in[\varphi]_* \menos [\psi]_*$.
\end{proof}

\begin{lemma}\label{lem:N_I-proper}
For any partition $I \in \Ior$ and any function $f \in \baire$ with $f \to \infty$, the family $\Nwf_I^f$ is a $\sigma$-ideal. Moreover,
\[
\Nwf_I^f=\Pwf(\cantor)
\Leftrightarrow
\lim_{n\to\infty}
\frac{2^{|I_n|}}{f(n)}=0.
\] 
\end{lemma} 

\begin{proof}
We first prove that $\Nwf_I^f$ is closed
under countable unions. Let
$\set{X_k}{k<\omega}\subseteq\Nwf_I^f$.
For each $k<\omega$, choose
$\varphi_k\in\Swf_{o(f)}^I$ such that
$X_k\subseteq [\varphi_k]_*$.

Since
\[
\lim_{n\to\infty}
\sum_{j\leq k}
\frac{|\varphi_j(n)|}{f(n)}=0
\]
for every $k<\omega$, we may choose a
strictly increasing sequence
$\seq {m_k}{k<\omega}$ such that
\[
\sum_{j\leq k}
\frac{|\varphi_j(n)|}{f(n)}
\leq\frac1{k+1}
\]
for all $n\geq m_k$. Define the slalom $\varphi$ by
\[
\varphi(n):=
\begin{cases}
\displaystyle\bigcup_{j\leq k}\varphi_j(n),
& m_k\leq n<m_{k+1},\\[3ex]
\emptyset,& n<m_0.
\end{cases}
\]
For $m_k\leq n<m_{k+1}$, we have
\[
\frac{|\varphi(n)|}{f(n)}
\leq
\sum_{j\leq k}
\frac{|\varphi_j(n)|}{f(n)}
\leq\frac1{k+1}.
\]
Consequently, $\varphi\in\Swf_{o(f)}^I$.
Moreover, for every $j<\omega$,
$\varphi_j(n)\subseteq\varphi(n)$ for
all $n\geq m_j$. Therefore,
\[
\bigcup_{j<\omega}X_j\subseteq [\varphi]_*,
\]
which shows that
$\bigcup_{j<\omega}X_j\in\Nwf_I^f$.
Closure under subsets follows immediately
from the definition. Since $f\to\infty$,
all singletons belong to $\Nwf_I^f$.

Define the slalom $\psi$ by $\psi(n):={}^{I_n} 2$ for every $n<\omega$. It is clear that $[\psi]_*=\cantor$. Thus, $\displaystyle\lim_{n\to\infty}\frac{2^{|I_n|}}{f(n)}=0$ implies that $\varphi\in \Scal^I_{o(f)}$, so $\cantor\in\Nwf^f_I$, i.e.\ $\Nwf^f_I = \pts(\cantor)$.

Conversely, suppose that $\Nwf_I^f=\Pwf(\cantor)$. Then there exists $\varphi\in\Swf_{o(f)}^I$ such that $[\varphi]_*=\cantor$, that is, $[\varphi]_*=[\psi]_*$.
Hence, by \autoref{fact:slalom-inclusion}, $\varphi(n)={}^{I_n}2$ for all but finitely many $n<\omega$.
Since $\varphi\in\Swf_{o(f)}^I$, we obtain $\displaystyle \lim_{n\to\infty}\frac{2^{|I_n|}}{f(n)}=0$.
\qedhere




\end{proof}

To establish the reformulation of $\NAwf$, we need the following technical result.

\begin{fact}\label{lem:int}
Let $I,J\in\Ior$ be such that $J$ is coarser than $I$, and let $\psi\in\prod_{k<\omega}\Pwf({}^{J_k}2)$.
Define $\psi^I$ by $\psi^I(n):=\{s{\restriction}I_n:s\in\psi(k)\}$ where $k<\omega$ is the unique integer such that $I_n\subseteq J_k$.
Then $\psi^I\in\prod_{n<\omega}\Pwf({}^{I_n}2)$, $|\psi^I(n)|\leq|\psi(k)|$ whenever $I_n\subseteq J_k$, and $[\psi]_*\subseteq[\psi^I]_*$.
\end{fact}




The preceding fact allows us to propose the following reformulation of $\NAwf$ in terms of $\vec\Nwf^f=\seq{\Nwf_I^f}{I\in\Ior}$.

\begin{theorem}
For every $f\in\omega^\omega$ diverging to infinity, $\NAwf = \bigcap_{I \in \mathbb I} \Nwf_I^f$.       
\end{theorem}

\begin{proof} 
Let $f\in\baire$ satisfy $f(n)\to\infty$. We first prove that $\NAwf\subseteq\bigcap_{I\in\Ior}\Nwf_I^f$. Let $X\in\NAwf$ and fix $I=\seq{I_n}{n<\omega}\in\Ior$. 
Define a strictly increasing sequence $\seq{m_k}{k<\omega}$ of natural numbers by setting $m_0=0$ and 
such that, 
for $k\ge 1$, $n\ge m_k \Rightarrow f(n)\ge k^2$. Let $J=\seq{J_k}{k<\omega}\in\Ior$ be given by $J_k = \bigcup_{m_k\le n < m_{k+1}} I_n$. 
By~\autoref{thm:shelah-NA-intro}, there exists $\psi\in\prod_{k<\omega}[{}^{J_k}2]^{\le k}$ such that $X\subseteq [\psi]_*$. Let $\varphi = \psi^I$ as in \autoref{lem:int}, so $X\subseteq[\psi]_* \subseteq [\varphi]_*$. Moreover, for $m_k\le n < m_{k+1}$ ($k\ge 1$), we have
\[
\frac{|\varphi(n)|}{f(n)} \le \frac{|\psi(k)|}{f(n)} \le \frac{k}{k^2} = \frac{1}{k}.
\]
Since $k\to\infty$ as $n\to\infty$, $\displaystyle\lim_{n\to\infty}\frac{|\varphi(n)|}{f(n)} = 0$, so $\varphi\in\Swf_{o(f)}^I$. Thus $X\in\Nwf_I^f$, proving $\NAwf\subseteq\bigcap_{I\in\Ior}\Nwf_I^f$.

Conversely, suppose $X\in\bigcap_{I\in\Ior}\Nwf_I^f$, and fix $I=\seq{I_n}{n<\omega}\in\Ior$. Since $X\in\Nwf_I^f$, there is $\psi\in\Swf_{o(f)}^I$ such that $X\subseteq[\psi]_*$.  Because $\lim_{n\to\infty}\frac{|\psi(n)|}{f(n)}=0$, there is $n_0<\omega$ such that $|\psi(n)|\leq f(n)$
for every $n\geq n_0$. Setting $\psi(n)=\emptyset$ for every $n<n_0$, we may assume that $|\psi(n)|\leq f(n)$ for every $n<\omega$, without changing $[\psi]_*$. Hence $X\in\NAwf$ by~\autoref{thm:shelah-NA-intro}.
\qedhere


\end{proof}

The monotonicity of $\vec\Nwf^f$ with respect to $\sqsubseteq$ may not hold in general, so we need to refine the relation $\sqsubseteq$ to obtain the desired monotonicity.

\begin{definition}\label{def:order}
    Let $f \in \baire$ be a function such that $f\to \infty$. The relation $\sqsubset^f$ on $\Ior$ is defined as follows: $I \sqsubset^f J$ if and only if:
    \begin{enumerate}[label=\rm(\arabic*)]
        \item\label{def:order:a} $I \sqsubseteq J$ and 
        \item\label{def:order:b} $\forall^\infty m\, \exists n$ either $I_m \subseteq J_n$ and $f(n)\leq f(m)$, or $I_m \subseteq J_{n} \cup J_{n+1}$ but $I_m \not\subseteq J_{n}$ and $I_m \not\subseteq J_{n+1}$, and $f(n)\cdot f(n+1)\leq f(m)$.
    \end{enumerate}
\end{definition}

\begin{lemma}
    The relation $\sqsubset^f$ is reflexive and transitive on $\Ior$.
\end{lemma}
\begin{proof}
    Reflexivity is clear.     
    We prove transitivity. Let $I^1,I^2,I^3\in\Ior$ such that $I^1\sqsubset^f I^2$ and $I^2\sqsubset^f I^3$. By transitivity of ${\sqsubseteq}$, $I^1\sqsubseteq I^3$.

    By \autoref{def:order} and since $f\to\infty$, whenever
    $I\sqsubset^f J$, we have
    \begin{equation}\label{eq:ord-i}
        \forall^\infty k<\omega\ \forall m<\omega\colon
        I_k\cap J_m\neq\emptyset\,\Rightarrow\,f(m)\leq f(k).
        \tag{$\oplus$}
    \end{equation}
   Since $I^1\sqsubseteq I^3$, for every sufficiently large
$n<\omega$ there is some $\ell<\omega$ such that
$I^1_\ell\subseteq I^3_n$. Hence, $I^3_n$ cannot be
properly contained in any $I^1_\ell$, so
\[
    \forall^\infty \ell<\omega\colon
    \big|\set{n<\omega}{I^3_n\cap I^1_\ell\neq\emptyset}\big|
    \leq 2.
\]
By finiteness of the intervals, we may assume that all the indices involved below are sufficiently large.
For all but finitely many $\ell<\omega$, we can split into the following two cases.
    \begin{enumerate}[align=left, leftmargin=1em, itemindent=!, label=\textbf{Case \arabic*.}]
    \item $I^1_\ell\subseteq I^3_n$ for some $n<\omega$. Pick an $m<\omega$ such that $I^1_\ell\cap I^2_m\neq\emptyset$, so
    $f(n)\leq f(m)\leq f(\ell)$ by \eqref{eq:ord-i}.

    \item $I^1_\ell$ intersects $I^3_n$ and $I^3_{n+1}$ for some $n<\omega$. Then $I^1_\ell\subseteq I^3_n \cup I^3_{n+1}$. Since $I^1 \sqsubseteq I^2$, there is some $m<\omega$ such that either $I^1_\ell \subseteq I^2_m$, or $I^1_\ell$ intersects both $I^2_m$ and $I^2_m$. In the first case, $f(m)\leq f(\ell)$ and $I^2_m$ intersects both $I^3_n$ and $I^3_{n+1}$, so $f(n)f(n+1)\leq f(m) \leq f(\ell)$ (because $I^2\sqsubset^f I^3$); in the second case, $f(m)f(m+1)\leq f(\ell)$, $I^2_m\cap I^3_n \neq \emptyset$ and $I^2_{m+1}\cap I^3_{n+1} \neq \emptyset$, thus $f(n)f(n+1) \leq f(m) f(m+1) \leq f(\ell)$.
    
    \end{enumerate}
  Therefore, \autoref{def:order}~\ref{def:order:b} holds, so $I^1\sqsubset^f I^3$.
\end{proof}

The following lemma records the monotonicity  induced by $\sqsubset^f$.

\begin{lemma}\label{lem:mon}
Let $f \in \baire$ be a function such that $f\to \infty$. If $I \sqsubset^f J$, then $\Nwf_J^f \subseteq \Nwf_I^f$.
\end{lemma}

\begin{proof}
Let $X\in\Nwf_J^f$. Choose
$\psi\in\Swf_{o(f)}^J$ such that $X\subseteq [\psi]_*$. To prove that $X \in \Nwf_I^f$, it suffices to construct a slalom $\varphi \in \Swf_{o(f)}^I$ such that $[\psi]_* \subseteq [\varphi]_*$. 

Since $I\sqsubset^f J$, there is an $M_0<\omega$ such that, for every
$m\ge M_0$, we can choose an $n(m)<\omega$ satisfying only one of the
following alternatives:
\begin{enumerate}[label=\rm($\boxtimes_\arabic*$)]
\item\label{boxtimes1}
$I_m\subseteq J_{n(m)}$ and $f(n(m))\le f(m)$;
\item\label{boxtimes2}
$I_m\subseteq J_{n(m)}\cup J_{n(m)+1}$,
$I_m\not\subseteq J_{n(m)}$,
$I_m\not\subseteq J_{n(m)+1}$, and
\[
f(n(m))f(n(m)+1)\le f(m).
\]
\end{enumerate}
Notice that $n(m)\to\infty$. Indeed, for every $N<\omega$, the set
$\bigcup_{n\le N+1}J_n$ is finite. Hence, for all sufficiently large
$m$,
\[
I_m\cap\bigcup_{n\le N+1}J_n=\emptyset.
\]
For such $m$, no $n\le N$ can witness either of the alternatives
above. Thus $n(m)>N$ eventually.

Define
$\varphi\in\prod_{m<\omega}[{}^{I_m}2]^{<\aleph_0}$ as follows.
For $m<M_0$, put $\varphi(m)=\emptyset$. If $m\ge M_0$ and
alternative \ref{boxtimes1} holds, let
\[
\varphi(m)
=
\set{s{\restriction} I_m}{s\in\psi(n(m))}.
\]
If alternative \ref{boxtimes2} holds, let
\[
\varphi(m)
=
\left\{
(s_0{\restriction}(I_m\cap J_{n(m)}))
\cup
(s_1{\restriction}(I_m\cap J_{n(m)+1}))
:
\begin{array}{l}
s_0\in\psi(n(m)),\\
s_1\in\psi(n(m)+1)
\end{array}
\right\}.
\]
We claim that $\varphi\in\Swf_{o(f)}^I$. In alternative \ref{boxtimes1},
\[
\frac{|\varphi(m)|}{f(m)}
\le
\frac{|\psi(n(m))|}{f(n(m))}.
\]
In alternative \ref{boxtimes2},
\[
\frac{|\varphi(m)|}{f(m)}
\le
\frac{|\psi(n(m))|}{f(n(m))}
\frac{|\psi(n(m)+1)|}{f(n(m)+1)}.
\]
Since $\psi\in\Swf_{o(f)}^J$ and $n(m)\to\infty$ when $m\to\infty$, both fractions above converge to zero. Hence
\[
\lim_{m\to\infty}\frac{|\varphi(m)|}{f(m)}=0,
\]
so $\varphi\in\Swf_{o(f)}^I$.

It remains to show that $[\psi]_*\subseteq [\varphi]_*$. Let
$x\in [\psi]_*$, and choose $N<\omega$ such that $x{\restriction} J_n\in\psi(n)$ for every $n\ge N$. Since $n(m)\to\infty$, there is $M\ge M_0$
such that $n(m)\ge N$ whenever $m\ge M$.

Fix $m\ge M$. In alternative \ref{boxtimes1}, $x{\restriction} I_m=(x{\restriction} J_{n(m)}){{\restriction}} I_m\in\varphi(m)$. In alternative \ref{boxtimes2}, both
$x{\restriction} J_{n(m)}\in\psi(n(m))$ and
$x{\restriction} J_{n(m)+1}\in\psi(n(m)+1)$, and therefore
\[
x{\restriction} I_m=\bigl((x{\restriction} J_{n(m)}){\restriction}(I_m\cap J_{n(m)})\bigr)\cup\bigl((x{\restriction} J_{n(m)+1}){\restriction}(I_m\cap J_{n(m)+1})\bigr)\in\varphi(m).
\]
Thus $x\in [\varphi]_*$, so $[\psi]_*\subseteq [\varphi]_*$. Consequently, $X\in\Nwf_I^f$.
\end{proof}

It remains to verify that the preorder $\la\Ior,\sqsubset^f\ra$ is directed, thereby completing the proof that $\vec{\Nwf}^f$ is a directed scheme of ideals. Rather than checking directedness directly, we show that $\langle\Ior,\sqsubset^f\rangle$ and $\langle\Ior,\sqsubseteq\rangle$ are Tukey equivalent. Since $\langle\Ior,\sqsubseteq\rangle$ is directed, the desired conclusion follows.

\begin{lemma}
$\la\Ior,\sqsubset^f\ra\eqT\la\Ior,\sqsubseteq\ra$ for any $f \in \baire$ with $f \to \infty$. In particular, $\la\Ior,\sqsubset^f\ra$ is a directed preorder, $\bfrak(\Ior,\sqsubset^f)=\bfrak$ and $\dfrak(\Ior,\sqsubset^f)=\dfrak$.
\end{lemma}

\begin{proof}
Clearly, $\la\Ior,\sqsubseteq\ra\leqT\la\Ior,\sqsubset^f\ra$, so we will prove $\la\Ior,\sqsubset^f\ra\leqT
\la\Ior,\sqsubseteq\ra$. To this end, we define maps $\Psi_-\colon\Ior\to\Ior$ and $\Psi_+\colon\Ior\to\Ior$ satisfying that, for any $I,J\in\Ior$, if $\Psi_-(I)\sqsubseteq J$,
then $I\sqsubset^f\Psi_+(J)$.

Set $\Psi_-(I)=I$. Given $J=\seq{J_n}{n<\omega}$, define $J'=\seq{J'_n}{n<\omega}$ by $J'_n:=J_{2n}\cup J_{2n+1}$ for every $n<\omega$. We now construct $J''=\Psi_+(J)$. Since $f\to\infty$, we can inductively define a strictly increasing sequence of integers $\seq{m_j}{j<\omega}$ such that:
\begin{itemize}
    \item $m_0=-1$.
    \item $m_{j+1}>m_j+1$.
    \item For every $m\geq m_{j+1}$, $f(m)>\max\{f(j+1),f(j+1)f(j+2)\}$.
\end{itemize}
Define $J''=\seq{J''_j}{j<\omega}$ by $J''_j:=\bigcup_{m_j<n\leq m_{j+1}}J'_n$ for every $j<\omega$. 

It remains to prove that $I\sqsubseteq J\Rightarrow I\sqsubset^f J''$ for any $I\in \Ior$. Assume that $I\sqsubseteq J$. Clearly, $I\sqsubseteq J''$, so it remains to verify clause~\ref{def:order:b} of the definition of $\sqsubset^f$. Choose $N<\omega$ such that, for every $k\geq N$, there is some $\ell<\omega$ such that $I_\ell\subseteq J_k$. Notice that, whenever $n>N$ and $I_m\cap J'_n\neq\emptyset$, each of the intervals
$J_N,\ldots,J_{2n-1}$ contains a distinct interval of $I$ preceding $I_m$. Hence $m\geq 2n-N>n$. Moreover, for every sufficiently large $n<\omega$, $J'_n$ contains some interval of $I$. Consequently, every sufficiently late interval of $I$ intersects at most two consecutive intervals of $J'$. Therefore, we can find $M<\omega$ such that
\begin{itemize}
    \item For every $m\geq M$, there is some $n<m$ such that either $I_m\subseteq J'_n$, or $I_m\subseteq J'_n\cup J'_{n+1}$ but $I_m\nsubseteq J'_n$ and $I_m\nsubseteq J'_{n+1}$.
    \item $I_M\cap J''_0=\emptyset$.
\end{itemize}
Fix $m\geq M$. We distinguish the following cases:
\begin{enumerate}[align=left, leftmargin=1em, itemindent=!,  label=\textbf{Case \arabic*.}]
    \item $I_m\subseteq J'_n$ for some $n<\omega$. Then $n<m$. Choose $j>0$ such that $J'_n\subseteq J''_j$. Then $m_j<n<m$, which implies $I_m\subseteq J''_j$ and $f(j)<f(m)$.

    \item $I_m\subseteq J'_n\cup J'_{n+1}$ for some $n<\omega$, but $I_m\nsubseteq J'_n$ and $I_m\nsubseteq J'_{n+1}$. Then $n<m$. We split into two subcases:
    
    \begin{enumerate}[align=left, leftmargin=1em, itemindent=!, topsep=\itemsep, label=\textbf{Subcase \arabic{enumi}.\arabic*.}]
     \item $J'_n\cup J'_{n+1}\subseteq J''_j$ for some $j>0$. Then $m_j<n<n+1\leq m_{j+1}$. Since $m_j<n<m$, we have $f(j)<f(m)$. Moreover, $I_m\subseteq J''_j$.

     \item  $J'_n\subseteq J''_j$ and $J'_{n+1}\subseteq J''_{j+1}$ for some $j>0$. Then $m_j<n=m_{j+1}<m$, which implies $f(j)f(j+1)<f(m)$. Moreover,
        $I_m\subseteq J''_j\cup J''_{j+1}$, but $I_m\nsubseteq J''_j$ and $I_m\nsubseteq J''_{j+1}$.
    \end{enumerate}
\end{enumerate}
Therefore, $I\sqsubset^f J''$.
\qedhere
\end{proof}

The results so far in this section indicate that we have constructed our desired directed scheme of ideals.

\begin{theorem}\label{thm:Nfsch}
    Whenever $f\in\baire$ diverges to infinity, $\vec{\Nwf}^f$ is a directed scheme of ideals (w.r.t.\ $\la\Ior,\sqsubset^f\ra$) and $\NAwf=\bigcap_{I\in \Ior}\Nwf^f_I$.
\end{theorem}

We next examine the relationship between the ideals $\Nwf_I^f$ and the classical ideals $\Nwf$, $\Mwf$ and $\Ewf$. The following lemma gives a criterion for these inclusions in terms of the sizes of the blocks of $I$ and the growth of $f$.

\begin{lemma}\label{lem:b5}
Let $I\in\Ior$ and let $f\in\baire$
satisfy $f\to\infty$. The following statements
are equivalent.
\begin{multicols}{3}
\begin{enumerate}[label=\rm(\roman*)]
    \item\label{b5ii}
    $\Nwf_I^f\subseteq\Ewf$.

    \item\label{b5i}
    $\Nwf_I^f\subseteq\Nwf$.

    \item\label{b5iv} $\Nwf_I^f\subseteq\Mwf$.

    \item\label{b5v} $\Nwf_I^f\neq\Pwf(\cantor)$.

    \item\label{b5iii} $\frac{2^{|I_n|}}{f(n)}$ does not converge to zero.
\end{enumerate}
\end{multicols}
\end{lemma}

\begin{proof}
Since $\Ewf\subseteq\Nwf\cap\Mwf$, the implications \ref{b5ii}$\,\Rightarrow\,$\ref{b5i} and \ref{b5ii}$\,\Rightarrow\,$\ref{b5iv}
are immediate.

Clearly, each one of \ref{b5i} and \ref{b5iv} implies \ref{b5v}. Moreover, \ref{b5iii}$\,\Leftrightarrow\,$\ref{b5v} follows from~\autoref{lem:N_I-proper}.



It remains to prove \ref{b5iii}$\,\Rightarrow\,$\ref{b5ii}. Choose $c\in(0,1]$ and an infinite set
$A\subseteq\omega$ such that $2^{|I_n|}\geq c f(n)$ for all $n\in A$. Let $X\in\Nwf_I^f$ and choose $\varphi\in\Swf_{o(f)}^I$ such that
$X\subseteq [\varphi]_*$.

For every $n\in A$, we have
\[
\frac{|\varphi(n)|}{2^{|I_n|}}
\leq
\frac{1}{c}\frac{|\varphi(n)|}{f(n)}.
\]
Since $\varphi\in\Swf_{o(f)}^I$, it follows that
\begin{equation}\label{eq:b5-ratio}
\lim_{\substack{n\to\infty\\n\in A}}
\frac{|\varphi(n)|}{2^{|I_n|}}=0.
\tag{$\otimes$}
\end{equation}

For each $m<\omega$, define
\[
G_m:=
\bigcap_{n\geq m}
\left\{
x\in\cantor:
x{\restriction} I_n\in\varphi(n)
\right\}.
\]
Clearly, $G_m$ is closed, being an intersection of clopen sets.

We claim that $G_m$ is null. Indeed, for every $n\in A$ with $n\geq m$,
\[
G_m\subseteq
\left\{
x\in\cantor:
x{\restriction} I_n\in\varphi(n)
\right\}.
\]
Consequently, 
\[
\mu(G_m)
\leq
\frac{|\varphi(n)|}{2^{|I_n|}}.
\]
By \eqref{eq:b5-ratio}, we conclude that $\mu(G_m)=0$. Thus each $G_m$ is closed and null.
In particular, each $G_m$ is nowhere dense. Since
\[
[\varphi]_*=\bigcup_{m<\omega}G_m,
\]
we obtain $[\varphi]_*\in\Ewf$. Finally, $X\subseteq [\varphi]_*$ implies $X\in\Ewf$, as required.
\end{proof}

To close this section, we explore the connections between the directed schemes $\vec\Nwf^f$ and $\vec\Mwf = \seq{\Mwf_I}{I\in\Ior}$, where the latter was studied in~\cite{CMR3} in connection with the meager-additive ideal, that is, $\MAwf = \bigcap_{I\in\Ior}\Mwf_I$. Recall that the base directed preorder of $\vec\Mwf$ is $\sqsubseteq$.

\begin{definition}\label{def:b2}
 Fix $I\in\Ior$. For $J\in\Ior$ and $y\in\cantor$, write 
\[A_{J,y}^I:=\set{x\in\cantor}{\forall^\infty n<\omega\, \exists k<\omega\, (I_k\subseteq J_n\text{\ and\ }x{\upharpoonright}I_k=y{\upharpoonright}I_k)},\]
which is an $F_\sigma$-meager set, and define \[\Mwf_I:=\set{X\subseteq\cantor}{\exists(J,y)\in\Ior\times\cantor\, (X\subseteq A_{J,y}^I)}.\]
\end{definition}

\begin{theorem}\label{thm:NA-MA-schemes}
Let $f\in\omega^\omega$ diverging to infinity. For every $I\in\Ior$, there is a partition
$J\in\Ior$, coarser than $I$, such that $I\sqsubset^f J$ and $\Nwf_J^f\subseteq\Mwf_I$. In particular, $\Nwf_J^f\subseteq\Nwf_I^f\cap\Mwf_I$. \
\end{theorem}

\begin{proof}
Fix $I=\seq{I_k}{k<\omega}\in\Ior$.
Since $f\to\infty$, we can choose a strictly
increasing sequence $\seq{t_n}{n<\omega}$ of natural numbers,
with $t_0=0$, such that for every $n<\omega$, $t_{n+1}-t_n\ge\max\{f(n),1\}$ and $f(k)\ge f(n+1)$ for all $k\ge t_{n+1}$.

Define $J=\seq{J_n}{n<\omega}$ by
\[
J_n=\bigcup_{t_n\le k<t_{n+1}}I_k.
\]
Clearly, $J$ is coarser than $I$. Moreover,
for every $m\ge t_1$, there is a unique
$n\ge1$ such that $t_n\le m<t_{n+1}$.
Hence $I_m\subseteq J_n$ and $f(n)\le f(m)$,
which shows that $I\sqsubset^f J$.

Now let $X\in\Nwf_J^f$. Choose
$\varphi\in\Swf_{o(f)}^J$ such that $X\subseteq [\varphi]_*$. Since
\[
\lim_{n\to\infty}
\frac{|\varphi(n)|}{f(n)}=0,
\] 
there is some $n_0<\omega$ such that $|\varphi(n)|\le f(n)\le t_{n+1}-t_n$ for all $n\ge n_0$. For each $n\ge n_0$, choose an injection $e_n\colon \varphi(n)\longrightarrow
[t_n,t_{n+1})$. We may therefore define $y\in2^\omega$
such that $y{\restriction} I_{e_n(s)}=s{\restriction} I_{e_n(s)}$ for every $n\ge n_0$ and every $s\in\varphi(n)$, assigning arbitrary
values to the remaining coordinates.

We claim that $[\varphi]_*\subseteq A^I_{J,y}$. Indeed, let $x\in [\varphi]_*$. For all sufficiently large $n<\omega$, we have $x{\restriction} J_n\in\varphi(n)$. Putting $k=e_n(x{\restriction} J_n)$, we obtain $I_k\subseteq J_n$ and $x{\restriction} I_k=(x{\restriction} J_n){\restriction} I_k=y{\restriction} I_k$. Thus $x\in A^I_{J,y}$, proving the claim.
Consequently, $X\subseteq [\varphi]_*\subseteq A^I_{J,y}$, so $X\in\Mwf_I$. This proves $\Nwf_J^f\subseteq\Mwf_I$.

Finally, since $I\sqsubset^f J$,~\autoref{lem:mon} yields $\Nwf_J^f\subseteq\Nwf_I^f$.
\end{proof}

Combining the previous theorem with the intersection representations of $\NAwf$ and $\MAwf$, we recover the following result of Shelah~\cite{shmn}.

\begin{corollary}
$\NAwf\subseteq\MAwf$.
\end{corollary}

\begin{proof}
Fix $f\in\omega^\omega$ with $f\to\infty$. Given $I\in\Ior$, choose $J\in\Ior$ as in ~\autoref{thm:NA-MA-schemes}.
Since $\NAwf=\bigcap_{K\in\Ior}\Nwf_K^f$, we obtain $\NAwf\subseteq\Nwf_J^f\subseteq\Mwf_I$. As $I\in\Ior$ was arbitrary, $\NAwf\subseteq\bigcap_{I\in\Ior}\Mwf_I=\MAwf$.
\end{proof}

\section{Cardinal characteristics}\label{sec:char}

We now consider the cardinal characteristics associated with $\vec\Nwf^f$ and their relation to those of $\NAwf$. As these characteristics can be formulated as \emph{localization cardinals}, we first review the localization relational systems and their cardinal characteristics.

\begin{definition}\label{defloc}
Let $b=\seq{b(n)}{n<\omega}$ be a sequence of nonempty sets, and let $h\in\baire$. Set
\begin{align*}
   \Swf(b,h)&:=\prod_{n<\omega} [b(n)]^{\leq h(n)}\\
   \Swf^*(b,h)&:=
\left\{
\varphi\in\prod_{n<\omega}[b(n)]^{<\aleph_0}:
\lim_{n\to\infty}\frac{|\varphi(n)|}{h(n)}=0
\right\}.
\end{align*}
We can allow the value $h(n)=0$. However, to make sense of the slaloms in $\Scal^*(b,h)$, we stipulate in this context:\footnote{In other words, for two natural numbers $m,n$ (and permitting $n=0$), let $\frac{m}{n}$ be the smallest non-negative real number $r$ such that $m\leq r n$. In this sense, $\frac{0}{0}=0$ and $\frac{m}{0}$ is undefined for all $m>0$.}
\[
\frac{m}{0} := 
\begin{cases}
    0 & \text{if $m=0$,}\\
    \infty & \text{otherwise.}
\end{cases}
\]

For two slaloms $\varphi$ and $\psi$, write $\varphi\sqsubseteq^*\psi$ if
\[
\forall^\infty n<\omega\, \bigl(\varphi(n)\subseteq\psi(n)\bigr).
\]
Define the following relational systems
\begin{align*}
 \mathbf{S}_{b,h}&:=
\langle\Swf^*(b,h),\Swf^*(b,h),\sqsubseteq^*\rangle.\\
\Lc(b,h)&:=
\left\la\prod b,\Swf(b,h),\in^*\right\ra.\\
\Lc^*(b,h)&:=
\left\la\prod b,\Swf^*(b,h),\in^*\right\ra.
\end{align*}
The localization cardinals are usually denoted by $\blc_{b,h}=\bfrak(\Lc(b,h))$ and $\dlc_{b,h}=\dfrak(\Lc(b,h))$.\footnote{In~\cite{KM,CKM}, these are denoted by $\vfa_{b,h}^\forall$ and $\cfrak_{b,h}^\forall$, respectively.} We also set
\[\minLc:=\min\set{\blc_{b,h}}{b\in\baire}\lay\supLc:= \sup\set{\dlc_{b,h}}{b\in\baire}\]
whenever $h\to\infty$. This cardinal does not depend on $h$, see e.g.~\cite{CMlocalc}.

For each $I=\seq{I_n}{n<\omega}\in\Ior$, we denote by ${}^{I}2$ the sequence $\seq{{}^{I_n}2}{n<\omega}$, so that $\prod{}^{I}2=\prod_{n<\omega}{}^{I_n}2$.
\end{definition}

The connections between localization and the directed schemes $\vec{\Nwf}^f$ is easy to observe.

\begin{fact}\label{NItukey}
For any $I\in\Ior$ and for any $f \in \baire$ diverging to infinity, 
\[\Nwf_I^f\eqT\mathbf{S}_{{}^{I}2,f}  \text{ and } \Cv_{\Nwf_I^f}\eqT \Lc^*({}^{I}2,f).\]
In particular,
\begin{align*}
    \add(\Nwf^f_I) & = \bfrak(\Sbf_{{}^I 2,f}), & \cof(\Nwf^f_I) & = \dfrak(\Sbf_{{}^I 2,f}),\\
    \non(\Nwf^f_I) & = \bfrak(\Lc^*({}^I 2,f)), & \cov(\Nwf^f_I) & = \dfrak(\Lc^*({}^I 2,f))
\end{align*}
\end{fact}

The above motivates us to investigate localization cardinals. We start with the following basic facts.


\begin{fact}\label{fct:mon}
Let $b$ and $b'$ be sequences of non-empty sets and $h,h'\in\baire$ such that, for all but finitely many $n<\omega$, $|b(n)|\leq |b'(n)|$ and $h'(n)\leq h(n)$. Then:
    \begin{enumerate}[label=\rm(\arabic*)]
        \item $\Lc(b,h)\leqT \Lc(b',h')$ and $\Lc^*(b,h)\leqT\Lc^*(b',h')$. In particular, 
        \begin{align*}
            \blc_{b',h'} &\leq \blc_{b,h}, & \dlc_{b,h} &\leq \dlc_{b',h'},\\
            \bfrak(\Lc^*(b',h')) & \leq\bfrak(\Lc^*(b,h)), & \dfrak(\Lc^*(b,h)) & \leq\dfrak(\Lc^*(b',h')).
        \end{align*}

        \item $\Sbf_{b,h}\leqT\Sbf_{b',h}$, in particular $\bfrak(\Sbf_{b',h})\leq\bfrak(\Sbf_{b,h})$ and $\dfrak(\Sbf_{b,h})\leq\dfrak(\Sbf_{b',h})$.
    \end{enumerate}
\end{fact}

\begin{fact}\label{fct:Lc^*Lc}
 In the context of \autoref{defloc}:
 \begin{enumerate}[label=\rm(\arabic*)]
     \item  $\Lc(b,h)\leqT\Lc^*(b,h)$. In particular, $\bfrak(\Lc^*(b,h))\leq\blc_{b,h}$ and $\dlc_{b,h}\leq\dfrak(\Lc^*(b,h))$.

     \item If $h\to\infty$, then $\Lc^*(b,h)\leqT\mathbf{S}_{b,h}$. In particular, $\bfrak(\mathbf{S}_{b,h})\leq\bfrak(\Lc^*(b,h))$ and $\dfrak(\Lc^*(b,h))\leq\dfrak(\mathbf{S}_{b,h})$.
 \end{enumerate}
\end{fact}

\begin{fact}\label{Lc*2}
$\Lc^*(b,h)\leqT\Lc(b,h')$  whenever $\frac{h'}{h}\to0$. In particular, $\blc_{b,h'}\leq\bfrak(\Lc^*(b,h))$ and $\dfrak(\Lc^*(b,h))\leq\dlc_{b,h'}$.
\end{fact}

\begin{corollary}
    If $h\in\baire$ diverges to infinity, then
    \begin{align*}
        \min\set{\bfrak(\Lc^*(b,h))}{b\in\baire} &= \minLc, & \sup\set{\dfrak(\Lc^*(b,h))}{b\in\baire} &= \supLc.
    \end{align*}
\end{corollary}

Thus, the following result follows from \autoref{NItukey}. 

\begin{theorem}
    If $f\in\baire$ diverges to infinity, then
    \[\minnon(\vec\Nwf^f) = \minLc \text{ and } \supcov(\vec\Nwf^f) = \supLc\]
\end{theorem}

It seems to be known that $\minLc\leq \supLc$. We revisit this result to show more connections with $\vec\Nwf^f$.

\begin{lemma}\label{lem:lcdual}
    Let $b$ and $b'$ be sequences of non-empty sets and $h,h'\in\baire$. Assume that, for all but finitely many $n<\omega$,
    \[\big|[b(n)]^{\leq h(n)}\smallsetminus \{\emptyset\}\big|\leq |b'(n)| \text{ and  }
        h(n) h'(n) < |b(n)|.\]
    Then $\Lc(b,h)^\perp \leqT \Lc(b',h')$. In particular, $\blc_{b,h}\leq \dlc_{b',h'}$ and $\blc_{b',h'} \leq \dlc_{b,h}$.
\end{lemma}
\begin{proof}
    This is a direct consequence of~\cite[Lem.~2.6]{KM}.\footnote{In the notation of the reference, note that $\aLc(b,h)^\perp\leqT \Lc(b,h)$.}
\end{proof}

\begin{corollary}\label{cor:minsup-}
    If\/ $\displaystyle \limsup_{n\to \infty}\frac{|b(n)|}{h(n)} =\infty$ then $\bfrak^\Lc_{b,h}\leq \supLc$ and $\minLc \leq \dfrak^\Lc_{b,h}$.
\end{corollary}
\begin{proof}
    Since $\Lc(b\frestr w,h\frestr w) \leqT \Lc(b,h)$ for any infinite $w\subseteq\omega$, wlog we can assume that $\displaystyle \lim_{n\to \infty}\frac{|b(n)|}{h(n)} =\infty$. This allows to find some $h'\in\baire$ diverging to infinity and satisfying $h(n)h'(n)<|b(n)|$ for all $n<\omega$, so the result follows by \autoref{lem:lcdual}.
\end{proof}

\begin{corollary}\label{cor:minsup}
    $\minLc\leq \supLc$.
\end{corollary}

In connection with $\vec\Nwf^f$, we also have:

\begin{theorem}
    If $f\in\baire$ diverges to infinity, $I\in\Ior$ and $\displaystyle \limsup_{n\to \infty}\frac{2^{|I_n|}}{f(n)} =\infty$, then 
    \[\non(\Nwf^f_I)\leq \supLc \text{ and }\minLc\leq \cov(\Nwf^f_I).\]
\end{theorem}
\begin{proof}
    Direct from \autoref{cor:minsup-}, \autoref{NItukey} and~\ref{fct:Lc^*Lc}.
\end{proof}

Concerning covering and uniformity numbers, 
the following is an immediate consequence of \autoref{lem:c0} and \autoref{thm:Nfsch}. Notice that the equality $\non(\NAwf) = \minLc$ was already known by Pawlikowski~\cite{paw85}.

\begin{theorem}\label{lem:b6}
Let $f \in \baire$ with $f \to \infty$, $I, J\in \Ior$ and let $D\subseteq\Ior$ be cofinal in $\la\Ior,\sqsubset^f\ra$.
If $I\sqsubset^f J$ then $\Cv_{\Nwf_I^f}\leqT\Cv_{\Nwf_J^f}\leqT\Cv_{\NAwf} \leqT \prod_{I\in D}\Cv_{\Nwf_I^f}$. In particular,  
        \begin{align*}
            \cov(\Nwf_I^f) & \leq\cov(\Nwf_J^f)\leq \supLc\leq\cov(\NAwf) \leq \dfrak\left(\prod_{I\in D}\Cv_{\Nwf_I^f}\right),\\
            \non(\NAwf) & =\minLc\leq\non(\Nwf_J^f)\leq \non(\Nwf_I^f).
        \end{align*}    
        
\end{theorem}

As a consequence of \autoref{lem:b5} and \autoref{thm:NA-MA-schemes}, we also have:

\begin{theorem}
 Let 
$I \in \Ior$ and 
$f\in\baire$ diverging to infinity.
\begin{enumerate}[label = \normalfont (\alph*)]
    \item If\/ $\cantor\notin\Nwf^f_I$ then  $\Cv_{\Ewf}\leqT\Cv_{\Nwf_I^f}$. In particular, 
    \[\non(\Nwf_I^f)\leq\non(\Ewf) \text{ and }\cov(\Ewf)\leq\cov(\Nwf_I^f).\]

    \item There is some partition $J\in \Ior$ coarser than $I$ such that
    \[\max\{\cov(\Nwf^f_I),\cov(\Mwf_I)\}\leq \cov(\Nwf^f_J) \text{ and } \non(\Nwf^f_J) \leq \min\{\non(\Nwf^f_I),\non(\Mwf_I)\}.\]

    \item $\supcov(\vec\Mwf)\leq \supLc$ and $\non(\NAwf)\leq \non(\MAwf)$.
\end{enumerate}
\end{theorem}

Notice that $\non(\NAwf)\leq \non(\MAwf)$ already follows from Shelah's $\NAwf\subseteq\MAwf$.

To calculate the additivity and cofinality numbers of $\Nwf^f_I$, we look at the cardinal characteristics of $\Sbf_{b,h}$ when $b\in\baire$. 
In this case, the localization structure $\Sbf_{b,h}$ can be seen as a density ideal over $\omega$. 


\begin{definition}\label{def:density}
\ \nopagebreak
\begin{enumerate}
    \item (Farah~{\cite[Def.~1.13.1]{Farah}}) Let $J\in\Ior$ and, for any $n<\omega$, let $\mu_n$ be a measure on $\pts(J_n)$. The \emph{density ideal} generated by $\bar\mu =\seq{\mu_n}{n<\omega}$ is the ideal $\Zwf_{\bar\mu}\subseteq\pts(\omega)$ defined by $a\in\Zwf_{\bar\mu}$ iff
    \[\lim_{n\to\infty}\mu_n(a\cap J_n)=0.\]
    
    \item When $b\colon\omega\to\omega\menos\{0\}$ and $h\in\baire$, let $J^{b}\in\Ior$ determined by $|J^b_n|=b(n)$, and define the measure $\mu^{b,h}_n$ on $\pts(J^b_n)$ such that each singleton has measure $\frac{1}{h(n)}$ (so infinity when $h(n)=0$). Let $\bar{\mu}^{b,h}=\seq{\mu^{b,h}_n}{n<\omega}$ and define $\Zwf_{b,h}:=\Zwf_{\bar\mu^{b,h}}$.

    \item Denote by $\Zwf$ the \emph{asymptotic density ideal} over $\omega$. Recall that $\Zwf = \Zwf_{b_*,b_*}$, where $b_*(n) := 2^n$.

    \item When $J$ is an ideal over $\omega$, $\add^*(J):=\bfrak(J,\subseteq^*)$ and $\cof^*(J):=\dfrak(J,\subseteq^*)$, where $\subseteq^*$ denotes the contention modulo finite.
    
\end{enumerate}
\end{definition}

\begin{fact}\label{fct:density}
    In the context of \autoref{def:density}:
    \begin{enumerate}[label = \normalfont (\alph*)]
        \item $\Zwf_{\bar\mu}$ is an analytic P-ideal.
        \item $\omega\notin \Zwf_{\bar\mu}$ iff\/ $\displaystyle \limsup_{n\to\infty} \mu_n(J_n)>0$. 
        \item $\Zwf_{\bar\mu}$ is tall iff\/ $\displaystyle \lim_{n\to\infty} \max_{k\in J_n}\mu_n(\{k\})=0$.\footnote{An ideal $J$ on $\omega$ is \emph{tall} if any infinite subset of $\omega$ contains an infinite set in $J$.} 

        \item $\omega\notin\Zwf_{b,h}$ iff\/ $\displaystyle \limsup_{n\to\infty}\frac{b(n)}{h(n)}>0$.

        \item $\Zwf_{b,h}$ is tall iff\/ $\displaystyle \lim_{n\to\infty}h(n)=\infty$.

        \item $\la \Zwf_{b,h},\subseteq^*\ra$ is isomorphic with $\Sbf_{b,h}$. In particular, $\la \Zwf_{b,h},\subseteq^*\ra \eqT \Sbf_{b,h}$, $\bfrak(\Sbf_{b,h})=\add^*(\Zwf_{b,h})$ and $\dfrak(\Sbf_{b,h}) = \cof^*(\Zwf_{b,h}) = \cof(\Zwf_{b,h})$. \color{amber} 
    \end{enumerate}
\end{fact}


The following results concerning the additivity and cofinality of analytic P-ideals will be useful for
determining the cardinal characteristics of $\Sbf_{b,h}$.

\begin{theorem}[{\cite[Thm.~2.2]{HHH}}]\label{thm:analytic-P-ideals}

  
    If $J$ is a tall density ideal, then $\add^*(J)=\add(\Nwf)$ and $\cof^*(J)=\cof(\Nwf).$
\end{theorem}

Consequently:

\begin{theorem}\label{cor:Sbh-addcof}
Let $b\in{}^\omega(\omega\smallsetminus\{0\})$ and $h\in\baire$. If $h\to\infty$ and $\limsup_{n\to\infty}\frac{b(n)}{h(n)}>0,$ then $\bfrak(\Sbf_{b,h})=\add(\Nwf)$ and $\dfrak(\Sbf_{b,h})=\cof(\Nwf).$
\end{theorem}

\begin{proof}
By \autoref{fct:density}, $\Zwf_{b,h}$ is a proper tall density ideal and $\Sbf_{b,h}\eqT\la\Zwf_{b,h},\subseteq^*\ra$. Hence, by \autoref{thm:analytic-P-ideals}, $ \bfrak(\Sbf_{b,h})=\add^*(\Zwf_{b,h})=\add(\Nwf)$ and  $\dfrak(\Sbf_{b,h})
=\cof^*(\Zwf_{b,h})=\cof(\Nwf).$
\end{proof}

Directly from the previous theorem and \autoref{NItukey}, we conclude:

\begin{theorem}\label{cor:addcofNwf_I^f}
Let $f\in\baire$ be such that $f\to\infty$ and  let $I\in\Ior$. If\/ $\cantor\notin\Nwf_I^f$, then \[\add(\Nwf_I^f)=\add(\Nwf) \text{ and }\cof(\Nwf_I^f)=\cof(\Nwf).\]
\end{theorem}

\begin{corollary}\label{minadd}
    If $f\in\baire$ diverges to infinity, then 
    \[\minadd(\vec\Nwf^f) = \add(\Nwf) \text{ and } \supcof(\vec\Nwf^f) =\cof(\Nwf).\]
\end{corollary}

As a consequence of \autoref{thm:c1}, we obtain: 

\begin{corollary}\label{cor:cofNA}
Let $f\in\baire$ diverge to infinity.  For any $D$ dominating in $\la \Ior, \sqsubset^f\ra$, we obtain
\[\NAwf \leqT \prod_{I\in D}\Nwf_I^f\leqT{}^{D}\Cv_{[\cof(\Nwf)]^{<\add(\Nwf)}}\] In particular, $\add(\Nwf)\leq\add(\NAwf)$ and \[\cof(\NAwf)\leq\cov\left(\left([\cof(\Nwf)]^{<\add(\Nwf)}\right)^{\dfrak}\right)\] 
\end{corollary}


For the sake of completeness, we look at the localization cardinal characteristics when $b$ is the constant sequence $\omega$. The following result is well-known.


\begin{theorem}[Bartoszyński]\label{thm:bj}
If $h\in\baire$ diverges to infinity then 
\[\Lc^*(\omega,h)\eqT \Lc(\omega,h) \eqT \Nwf.\]
In particular, their associated cardinal characteristics are $\add(\Nwf)$ and $\cof(\Nwf)$.
\end{theorem}
\begin{proof}
    For a proof of $\Nwf\eqT \Lc(\omega,h)$, see~\cite[Thm.~4.2]{CMlocalc}. On the other hand, by \autoref{fct:Lc^*Lc} and~\ref{Lc*2}, $\Nwf\eqT \Lc(\omega,h)\leqT \Lc^*(\omega,h) \leqT \Lc(\omega,h')\eqT \Nwf$, where $h'\in\baire$ satisfies $\frac{h'}{h}\to 0$.
\end{proof}

We can show a similar result for $\Sbf_{\omega,h}$.

\begin{theorem}
    If $h\in\baire$ diverges to infinity, then 
    \[\bfrak(\mathbf{S}_{\omega,h})=\add(\Nwf) \text{ and } \dfrak(\mathbf{S}_{\omega,h})=\cof(\Nwf).\]    
\end{theorem}
\begin{proof}
    Clearly $\Nwf\eqT\Lc^*(\omega,h)\leqT \Sbf_{\omega,h}$, so $\bfrak(\Sbf_{\omega,h})\leq \add(\Nwf)$ and $\cof(\Nwf)\leq \dfrak(\Sbf_{b,h})$. To show the converse inequality, whenever $D\subseteq\baire$ is dominating, any $\varphi\in\Scal^*(\omega,h)$ is equal modulo finite to some slalom in $\bigcup_{b\in D}\Scal^*(b,h)$. Thus, by \autoref{cor:Sbh-addcof}, one can show that 
    \begin{align*}
        \dfrak(\Sbf_{\omega,h}) & \leq \sup(\{\dfrak\}\cup\set{\dfrak(\Sbf_{b,h})}{b\in\baire}) = \cof(\Nwf),\\
        \bfrak(\Sbf_{\omega,h}) & \geq \min(\{\bfrak\}\cup\set{\bfrak(\Sbf_{b,h})}{b\in\baire}) = \add(\Nwf).\qedhere
    \end{align*}
\end{proof}





\section{Consistency results}\label{sec:cons}

The consistency of $\cof(\NAwf)<\cfrak$ (\autoref{thm:main-cons-cofNA}) follows from the following result.

\begin{theorem}\label{modelamoeba}
Let $\theta\leq\lambda$ and $\nu$ be uncountable cardinals such that
$\theta$ is regular, $\dfrak_\theta=\nu$, and
$\lambda^{\aleph_0}=\lambda$. Then there is a ccc poset forcing $\add(\Nwf)=\cof(\Nwf)=\theta$, $\lambda=\cfrak$, and $\cof(\NAwf)\leq \nu$.
\end{theorem}

Here, $\dfrak_\theta$ is the canonical dominating number of ${}^\theta \theta$, which coincides with $\dfrak(\la\theta,\leq\ra^\theta)$ (pointwise $\leq$ everywhere). It can be increased by adding $\theta$-Cohen reals when $\theta$ is regular.

\begin{proof}
Let $\Aor_\pi$ be the FS iteration of amoeba forcing of length
$\pi=\lambda\theta$. It is well known that  $\Aor_\pi$ forces
$\add(\Nwf)=\cof(\Nwf)=\theta$ and $\cfrak=\lambda$.
We are left to show that $\Aor_\pi$ forces $\cof(\NAwf)\leq\nu$.
Since $\Aor_\pi$ is ccc, the equality $\dfrak_\theta=\nu$ is preserved
in the generic extension. Therefore, by \autoref{cor:cofNA}, $\cof(\NAwf)\leq \cov\left(([\theta]^{<\theta})^\theta\right) = \dfrak_\theta=\nu$.
\end{proof}

Finally, \autoref{thm:main-cons-four} follows from the following result.

\begin{theorem}\label{thm:4NI}
Let $\theta\leq\vartheta\leq \nu$ be uncountable regular cardinals and $\lambda=\lambda^{\aleph_0}\geq \nu$ satisfying $\cof([\lambda]^{<\theta}) = \lambda$. Then there is a ccc poset forcing
\begin{align*}
    \add(\Nwf)=\bfrak=\theta \leq \minLc=\non(\Mwf)=\vartheta
    \leq \cov(\Mwf)=\supLc=\nu  \leq \dfrak=\cfrak=\lambda.
\end{align*}
Consequently, for any $\Iwf \in \{\Mwf,\Ewf\}\cup\set{\Nwf^f_I}{I\in\Ior,\ f\to\infty, \cantor\notin\Nwf^f_I} \cup \set{\Mwf_I}{I\in\Ior}$, 
\[\add(\Iwf)=\theta \leq \non(\Iwf)=\vartheta \leq \cov(\Iwf)=\nu \leq \cof(\Iwf)=\lambda.\]
\end{theorem}
\begin{proof}
    The ccc forcing is obtained by a matrix iteration construction. Many elements will just be presented as black boxes, as technicalities will be cited from previous work. For example, to control $\minLc$ and $\supLc$, we use the \emph{localization forcing} $\Loc_{b,h}$, as defined in~\cite[Sec.~2.3]{Car23}. For this proof, we only need to know that, whenever $b\colon\omega\to[1,\omega]$ and $h\to\infty$, this poset is $\sigma$-linked, adds a slalom in $\Scal(b,h)$ that $\Lc(b,h)$-dominates the reals in $\prod b$ from the ground model (so it can be used to increase $\blc_{b,h}$), and in the case that $b\in\baire$ it satisfies a strong property for not adding dominating reals (which will be discussed later).

    Fix $h\in\baire$ (in the ground model) diverging to infinity. 
    We construct a matrix iteration $\seq{\Por_{\alpha,\xi}}{\alpha\leq\gamma,\ \xi\leq\pi}$, where $\gamma:=\lambda+\nu$ and $\pi:=\lambda\nu\vartheta$ (sum and product on the ordinals), by recursion on $\xi\leq\pi$ as below. We use $V_{\alpha,\xi}$ to denote the $\Por_{\alpha,\xi}$-generic extension.
    \begin{enumerate}[label = \normalfont (M\arabic*)]
        \item $\Por_{\alpha,0}=\{\emptyset\}$ (the trivial forcing) for all $\alpha\leq\gamma$.
        
        \item At the successor stage $\xi+1$, pick some $\Delta(\xi)<\gamma$, but set $\Delta(\xi)=\xi+1$ whenever $\xi<\gamma$. Let $\Qnm_\xi$ be the $\Por_{\Delta(\xi),\xi}$-name of a poset as follows:
        \[
            \Qnm_\xi =
            \begin{cases}
                \Cor & \text{if $\xi<\gamma$},\\
                \Loc_{\dot b_\xi,h}^{V_{\Delta(\xi),\xi}} & \text{if $\xi\geq \gamma$ is even,}\\[1ex]
                \Loc_{\omega,h}^{\dot N_\xi} & \text{if $\xi\geq\gamma$ is odd.}
            \end{cases}
        \]
        Here, $\Cor$ denotes Cohen forcing, $\dot b_\xi$ is some $\Por_{\Delta(\xi),\xi}$-name of a real in $\baire$, and $\dot N_\xi$ is some $\Por_{\Delta(\xi),\xi}$-name of a transitive model of $\thzfc$ of size $\theta_\xi < \theta$ (where this $\theta_\xi$ is previously fixed in the ground model). We clarify later how these names are chosen.
        
        Define $\Por_{\alpha,\xi+1}=\Por_{\alpha,\xi}\ast \Qnm_{\alpha,\xi}$, where 
        \[\Qnm_{\alpha,\xi}:=
            \begin{cases}
                \Qnm_\xi & \text{if $\alpha\geq\Delta(\xi)$,}\\
                \{\emptyset\} & \text{if $\alpha<\Delta(\xi)$.}
            \end{cases}
        \]

        \item At the limit stage $\eta$, let $\Por_{\alpha,\eta}$ be the direct limit of $\seq{\Por_{\alpha,\xi}}{\xi<\eta}$.
    \end{enumerate}
    The theory of matrix iterations guarantee that $\Por_{\alpha,\xi}\subsetdot \Por_{\beta,\eta}$ whenever $\alpha\leq\beta\leq\gamma$ and $\xi\leq\eta\leq\pi$, and that $\Por_{\gamma,\xi}$ is the direct limit of $\seq{\Por_{\alpha,\xi}}{\alpha<\gamma}$ for all $\xi\leq \pi$. See details in e.g.~\cite[Sec.~2]{BCM} and~\cite[Sec.~4.3]{CM}.

    Put $\Por:=\Por_{\gamma,\pi}$. It is clear that $\Por$ forces $\cfrak=\lambda$. 

    Cohen and the localization forcings satisfy a property known as \emph{(uniformly) $\sigma$-uf-linked}, which is a strong iterable property for not adding dominating reals (see~\cite[Sec.~3.1]{BCM},  \cite[Rem.~3.31]{mejiavert}, and~\cite[Lem.~4.10]{Car23}). On the other hand, our iteration also uses localization forcing restricted to a model of size $\theta_\xi$, so this poset is (uniformly) $\theta_\xi$-uf-linked. Therefore, the matrix is a \emph{$<\,\theta$-uf-extendable} simple matrix iteration, as defined in \cite[Def.~4.1]{BCM}, and then we have by \cite[Thm.~4.4]{BCM} that $\Por$ forces $\bfrak\leq\theta$ and $\lambda\leq \dfrak$ (and even $\Cv_{[\lambda]^{<\theta}}\leqT\la\baire,\leq^*\ra$, see also~\cite[Lem.~3.2]{Mminicourse}).

    For $\alpha<\gamma$, let $\dot c_\alpha$ be the $\Por_{\alpha+1,\alpha+1}$-name of the Cohen real over $V_{\alpha+1,\alpha}$ added by $\Qnm_\alpha$. Since $V_{\alpha,\alpha}=V_{\alpha,\alpha+1}$, this real is Cohen over $V_{\alpha,\alpha+1}$, and by \cite[Cor.~4.31]{CM22} it is Cohen over $V_{\alpha,\pi}$. Now $\Por$ is the direct limit of $\seq{\Por_{\alpha,\pi}}{\alpha<\gamma}$, so any Borel meager set in the final extension can only cover a bounded fragment of the sequence $\seq{\dot c_\alpha}{\alpha<\gamma}$, which shows that $\Por$ forces $\nu=\cf(\gamma)\leq \cov(\Mwf)$ (and even $\nu\eqT\gamma\leqT \Cv_\Mwf$). On the other hand, $\Por$ is obtained by a FS iteration of length $\pi$ and $\cf(\pi)=\vartheta$, so the Cohen reals added at limit stages can be used to force $\non(\Mwf)\leq \vartheta$.

    The remaining part of the proof depends on the choice of $\Delta(\xi)$, $\dot b_\xi$ and $\dot N_\xi$. Let $E$ be the set of even ordinals in $[\gamma,\pi)$, and $E'$ the set of odd ordinals in the same interval. The function $\Delta$ is defined (for $\xi\geq\gamma$) such that, 
    \begin{enumerate}[resume*]
        \item  for any $\delta<\nu\vartheta$ and $\alpha<\gamma$, the sets 
    \begin{align*}
        E_{\delta,\alpha} & :=\set{\xi\in E\cap[\gamma+\lambda\delta,\gamma+\lambda(\delta+1))}{\Delta(\xi)=\alpha},\\   
        E'_{\delta,\alpha} & :=\set{\xi\in E'\cap[\gamma+\lambda\delta,\gamma+\lambda(\delta+1))}{\Delta(\xi) = \alpha}
    \end{align*}
    have size $\lambda$. 
    \end{enumerate}
    The set of names $\set{\dot b_\xi}{\xi\in E}$ is constructed such that,
    \begin{enumerate}[resume*]
        \item for any $\delta<\nu\vartheta$ and $\alpha<\gamma$, $\set{\dot b_\xi}{\xi\in E_{\delta,\alpha}}$ is forced to enumerate $\baire\cap V_{\alpha,\gamma+\lambda\delta}$ without repetitions.
    \end{enumerate}
    For $\xi\in E$, let $\dot\varphi_\xi$ be the $\Por_{\Delta(\xi),\xi+1}$-name of the $\Lc(\dot b_\xi,h)$-dominating slalom over $V_{\Delta(\xi),\xi}$ added by $\Qnm_\xi$. We will show that $\Por$ forces that, for any $b\in\baire$ and $F\subseteq\prod b$ of size ${<}\, \vartheta$, there is some $\xi\in E$ such that $b=\dot b_\xi$ and $\dot \varphi_\xi$ localizes all reals in $F$. Since there are $\max\{|\gamma|,|\nu\vartheta|\}=\nu$ many such slaloms, this shows that $\vartheta\leq\blc_{b,h}$ and $\dlc_{b,h}\leq\nu$, and ultimately $\vartheta\leq\minLc$ and $\supLc\leq \nu$. 

    So let $\dot b$ be a (nice) $\Por$-name of a real in $\baire$ and $\hat{F}$ a set of (nice) $\Por$-names of reals in $\prod \dot b$ of size ${<}\, \vartheta$. Then, there are $\delta<\nu\vartheta$ and $\alpha<\gamma$ such that $\dot b$ and $\dot F$ are $\Por_{\alpha,\gamma+\lambda\delta}$-names. In the $\Por$-extension, $b = b_{\xi}$ for some $\xi\in E_{\delta,\alpha}$ and $F\subseteq \prod b\cap V_{\Delta(\xi),\xi}$, so $x\in^*\varphi_\xi$ for all $x\in F$.

    It remains to show that $\Por$ forces $\theta\leq\add(\Nwf)$. For this purpose, the set of names $\set{\dot N_\xi}{\xi\in E'}$ is constructed such that, 
    \begin{enumerate}[resume*]
        \item for any $\delta<\nu\vartheta$ and $\alpha<\gamma$, $\set{\baire\cap\dot N_\xi}{\xi\in E'_{\delta,\alpha}}$ is forced to be cofinal in $[\baire]^{<\theta}\cap V_{\alpha,\gamma+\lambda\delta}$.
    \end{enumerate}
    This is possible because $\Por_{\alpha,\gamma+\lambda\delta}$ forces $\cfrak=\lambda$, $\cof([\lambda]^{<\theta})=\lambda$ holds in $V$ and ccc posets preserve this identity. A similar argument to show $\vartheta\leq\minLc$ can be used to prove that $\Por$ forces that any $F\subseteq\baire$ of size ${<}\, \theta$ can be $\Lc(\omega,h)$-dominated by the slalom added by $\Qnm_\xi$ for some $\xi\in E'$.
\end{proof}

\begin{remark}
    In the previous proof, 
    if one uses the coordinates $\xi=\gamma+\lambda\delta$ for $\delta<\nu\vartheta$ to iterate with the random forcing of $V_{\Delta(\xi),\xi}$, one can force in addition that \[\add(\Nwf)=\theta \leq \cov(\Nwf)=\vartheta \leq \non(\Nwf)=\nu \leq \cof(\Nwf)=\lambda.\]
    Here, $\Delta$ must also satisfy that, for any $\alpha<\gamma$ the set $\set{\delta<\nu\vartheta}{\alpha=\Delta(\gamma+\lambda\delta)}$ is cofinal in $\nu\vartheta$.
\end{remark}

{\small
\bibliography{biblio-mejia20261204}
\bibliographystyle{alpha}
}


\end{document}